\documentclass{amsart}

\usepackage[margin=1in]{geometry}
\usepackage{tikz}
\usetikzlibrary{calc,intersections,angles,quotes}

\usepackage[outline]{contour}
\contourlength{0.8pt}

\usepackage{enumitem}
\setlist[enumerate]{topsep=0pt} 

\usepackage{amsmath, amsfonts, amssymb, amsthm}

\numberwithin{equation}{section}

\DeclareMathOperator{\argmin}{argmin} 
\DeclareMathOperator{\bary}{bary} 
 
\DeclareMathOperator{\dist}{dist} 
\DeclareMathOperator{\Div}{div}  
\DeclareMathOperator{\Id}{Id} 
\DeclareMathOperator{\Per}{Per} 
\DeclareMathOperator{\sdist}{sdist} 
\DeclareMathOperator{\sgn}{sgn}

\newcommand{\ssubset}{\subset\joinrel\subset} 

\newtheorem{theorem}{Theorem}[section]
 
\newtheorem{prop}[theorem]{Proposition}
\newtheorem{lem}[theorem]{Lemma}
 
\newtheorem{cor}[theorem]{Corollary} 
\newtheorem{definition}[theorem]{Definition}

\usepackage{hyperref}

\usepackage{xcolor}

\title{Symmetry, Separation, and Stability for the Volume-Preserving Mean Curvature Flow}

\author{Dohyun Kwon}
\address{
School of Mathematics \& Computing (Computational Science \& Engineering), Yonsei University, Republic of Korea}
\address{Center for AI and Natural Sciences, Korea Institute for Advanced Study, Republic of Korea}
\email{dohyunkwon@yonsei.ac.kr}

\author{Hunter Liu}
\address{Department of Mathematics, UCLA, Los Angeles, USA}
\email{hunterliu@math.ucla.edu}

\begin{document}
\begin{abstract}
    This paper studies the stability of the mean curvature flow 
    with a volume constraint. 
    Based on a novel application of a comparison argument
    involving reflection symmetries, 
    we show that in flat flow solutions 
    to the volume-preserving mean curvature flow  
    starting from initial data 
    decomposed into pieces that are sufficiently far apart, 
    these pieces remain far for all time. 
    Moreover, if they are initially ordered, then they remain so. 
    Finally, we apply these arguments 
    to obtain new stability results for flat flow solutions. 
\end{abstract}

\maketitle

\section{Introduction} 
\label{sec:intro}

The volume-preserving mean curvature flow is an evolution of sets \(\Omega (t) \subseteq \mathbb{R}^d\) for $t \geq 0$ satisfying
\begin{equation}
\label{eq:vpmcf}
    V=-H+\lambda(t) \hbox{ on } \partial \Omega(t).
\end{equation}
Here \(V\) is the outward normal velocity 
and \(H\) is the mean curvature on \(\partial \Omega(t) \), 
with the sign convention that \(H>0\) on spheres.
The Lagrange multiplier
\[
    \lambda(t)=
    \frac{\int_{\partial\Omega(t)}H(x,t)\,d\mathcal H^{d-1}}
         {\mathcal H^{d-1}(\partial\Omega(t))}
\]
preserves the enclosed volume: \(|\Omega(t)|=|\Omega(0)|\). Formally, \eqref{eq:vpmcf} is the \(L^2\) 
gradient flow of the perimeter under a fixed-volume constraint.
This variational structure raises two related questions: 
whether the flow converges to an equilibrium, 
and which features of the initial set
determine that equilibrium. 

The first question has had substantial progress in low dimensions. 
Working with the weak ``flat flow solutions'' 
    of Mugnai, Seis, and Spadaro \cite{mugnai2016}, 
which were in turn adapted from the minimising movement schemes
of Almgren, Taylor, and Wang \cite{ATW1993} 
and Luckhaus and Sturzenhecker \cite{luckhaus1995implicit}, 
Julin and Niinikoski \cite{julin2020} 
proved asymptotic convergence to unions of equal balls 
in dimensions two and three, 
though the centres depended on time. 
In the plane, 
Julin, Morini, Ponsiglione, and Spadaro \cite{julin2022} 
strengthened this 
to exponential convergence to a fixed union of equal disks.
In three dimensions,
Julin, Morini, Oronzio, and Spadaro \cite{julin2024} 
proved exponential convergence 
when the limiting balls remain uniformly separated. 
Later, Arya, Jeon, and Julin \cite{arya2026eventual} proved
eventual smoothness and smooth exponential convergence 
in dimensions two and three 
when the asymptotic perimeter lies below the two-ball threshold. 

We note that weak solutions are necessary: 
topological changes such as disappearing pieces, 
merging components, and ``neck-pinches'' may occur. Other weak formulations of \eqref{eq:vpmcf} exist, such as the viscosity solutions of Kim and Kwon \cite{Kim2020star}. 
Using phase-field approximations in a periodic setting,
Takasao \cite{takasao2017existence,takasao2023existence}
constructed global varifold \(L^2\)-flows.
Chiesa and Takasao \cite{chiesa2026}
subsequently established the existence of Brakke flows.

Complementarily, 
two relevant criteria concern the initial perimeter 
and closeness to a sphere.
One is from the monotonicity of \(\Per \Omega (t)\): 
if \(\Per \Omega (0)\) is smaller 
    than the two-ball perimeter threshold, 
\(\Omega (t)\) must converge to a single ball. 
The other is closeness to a sphere.
Escher and Simonett \cite{escher1998volume} showed 
for small graphical perturbations of spheres 
in the little H\"older space \(h^{1+\alpha}\), \(0<\alpha<1\), 
smooth solutions to \eqref{eq:vpmcf} exist for all time 
and converge smoothly and exponentially to a single ball. 
Antonopoulou, Karali, and Sigal
    \cite{antonopoulou2010stability} 
showed an analogous result under stronger Sobolev assumptions. 
Kim and Kwon \cite{Kim2020star} show 
that for small Lipschitz perturbations of spheres, 
their viscosity solutions converge to a sphere exponentially fast.

This illustrates a wide gap in our understanding. 
On one hand, 
there is a large collection of qualitatively distinct 
limiting profiles for solutions to \eqref{eq:vpmcf}; 
on the other, 
we only have very coarse information 
that can select candidate long-term profiles 
given the initiam datum. 
Often we have none: 
very little in this direction is known 
when \(\Omega(0)\) has many connected components, for intsance. 

Our work identifies geometric features of \(\Omega (0)\) 
that are preserved under flat flow solutions to \eqref{eq:vpmcf} 
    (see Section \ref{sec:preliminary}), 
leading to new separation and stability results in low dimensions. 
The key development is that symmetries of separated components 
are preserved by the flow: 
pieces cannot become ``less spherical'' 
unless they merge with each other. 
Under concrete assumptions on the initial data, 
these preserved symmetries 
imply the continued separation of initial pieces 
and the stability of spheres.

Our first theorem gives the separation criterion. 
No connectedness assumption is imposed on the pieces. 
Here and below, 
\(\omega_d=\left\lvert B_1(0) \right\rvert\) 
is the volume of the unit ball in \(\mathbb{R}^d\).

\begin{theorem}
\label{theorem:separation} 
    Let \(2\leq d\leq7\), 
    and let \(\Omega(0)\subseteq\mathbb R^d\) be 
    a nonempty bounded set of finite perimeter. 
    Suppose that 
    \(\Omega(0)=\Omega_1(0)\sqcup\cdots\sqcup\Omega_n(0)\) 
    is \emph{well-separated}: 
    for each \(i = 1,\ldots, n\), 
    there exist \(x_i\in \mathbb{R}^d\) and \(r_i > 0\) 
    such that 
    \(\Omega _i \subseteq B _{r_i}\left( x_i \right) 
    	\subseteq \overline{B} _{R_i} \left( x_i \right)\), 
    where 
    \[ 
    	R_i = \omega _d ^{-1/d } 
            \left\lvert \Omega (0) \right\rvert ^{1/d } + 4r_i
    \]
    and \(\overline{B} _{R_i}\left( x_i \right)\) 
    are pairwise disjoint. 

    Then, for any flat flow \(\Omega (t)\) 
    starting from \(\Omega (0)\) 
    (see Definition \ref{def:approx-flat-flow}), 
    one has 
    \(\Omega (t) = \Omega _1(t)\sqcup \cdots \sqcup \Omega _n(t)\)
    with \(\Omega _i(t) = B_{R_i}\left( x_i \right)\cap \Omega(t)\)
    for each \(i = 1,\ldots, n\) and any \(t \geq 0\). 
\end{theorem}

The separation condition in Theorem \ref{theorem:separation} 
cannot be weakened to a condition 
that \(\dist \left( \Omega _i(0), \Omega _j(0) \right)\) 
is sufficiently large for \(i\neq j\). 
If \(\Omega (0)\) is the union of two very large and thin tori
that are ``linked'' together in \(\mathbb{R}^3\), 
then over time the tori shrink 
and they will eventually cease to be separated. 

Upon identifying the separate pieces of a flat flow solution, 
one can deduce the preservation of additional features 
of the initial data. 
The first of these is an ordering: 

\begin{definition} 
\label{def:ordering} 
    For \(A, B\subseteq \mathbb{R}^d\), 
    we write \(A \prec B\) if and only if 
    there exists an isometry \(Q : \mathbb{R}^d \to \mathbb{R}^d\)
    such that \(\overline{Q(A)} \subseteq B^\circ\).
    (For a set \(S\subseteq \mathbb{R}^d\),
    \(\overline{S}\) and \(S^\circ\) denote
    the closure and interior of \(S\), respectively.)
    For any such \(Q\), we say ``\(Q\) witnesses \(A\prec B\)''.
\end{definition} 

\begin{prop}
\label{prop:preserved-order}
    Under the assumptions of Theorem~\ref{theorem:separation},
    let \(\Omega(t)\) be any flat flow 
        starting from \(\Omega(0)\), 
    with the pieces \(\Omega_i(t)\) defined there. 
    If an isometry \(Q\) witnesses \(\Omega_i(0)\prec\Omega_j(0)\) 
    for some \(i,j\), 
    then for all times \(t \geq 0\) 
    \(Q\) continues to witness \(\Omega _i(t) \prec \Omega _j(t)\).
    Moreover, 
    \[
        \dist \left( 
            Q\left(\partial \Omega _i(t)\right), 
            \partial \Omega _j(t) 
        \right) \geq \dist \left( 
            Q\left(\partial \Omega _i(0)\right), 
            \partial \Omega _j(0) 
        \right) > 0. 
    \]
\end{prop}

Consider now the situation in dimensions \(2\) and \(3\), 
where flat flow solutions are known to converge 
to disjoint unions of equally sized balls. 
Theorem \ref{theorem:separation} 
limits the spatial distribution of the limiting balls, 
and Proposition \ref{prop:preserved-order} 
prohibits the ``smaller pieces'' from surviving in the limit. 
Thus the long-time profile of a flat flow solution 
is in this sense determined 
by only the largest pieces of the initial data. 

Let us now suppose that the \(\prec\)-largest piece 
of a well-separated initial datum 
is already close to a sphere. 
We show that in dimensions \(2\leq d \leq 7\), 
this remains true for all time, 
and in particular a single-ball long-term limit 
can be identified for dimensions \(2\) and \(3\). 

Closeness to a sphere refers to graphicality, 
with the parameterising function being small in the Lipschitz norm.
More specifically, 
we define the Lipschitz norm on a sphere \(\partial B_R(x)\) as 
\[
    \|f\|_{C^{0,1}(\partial B_R(x))}
    =\sup_{y\in\partial B_R(x)}|f(y)|
     +\sup_{\substack{y,z\in\partial B_R(x)\\y\ne z}}
       \frac{|f(y)-f(z)|}{|y-z|}.
\]
We call \(\partial S\) 
the radial graph of \(f\) over \(\partial B_R(x)\) if
\[
    \partial S = \left\lbrace 
        x+(R+f(x+R\xi))\xi : \xi\in\mathbb S^{d-1}.
    \right\rbrace.
\]
H\"older and Sobolev norms are defined analogously. 

\begin{theorem}
\label{theorem:one-stable}
    Under the assumptions of Theorem \ref{theorem:separation}, 
    suppose that \(\Omega_1(0)\) is the biggest piece.
    There exist constants \(\epsilon_0>0\) and \(C\geq1\), 
    depending only on \(n,d,|\Omega(0)|\), 
    with the following property.

    If \(\partial\Omega_1(0)\) is the radial graph 
    of \(f_0\) over \(\partial B_R(x_0)\), 
    where \(R>0\) and
    \[
        \|f_0\|_{C^{0,1}(\partial B_R(x_0))}\leq\epsilon_0,
    \]
    then, 
    for every flat flow \(\Omega(t)\) starting from \(\Omega(0)\),
    the pieces \(\Omega_i(t)\) defined 
        in Theorem \ref{theorem:separation}
    have the following properties. 
    \begin{enumerate}[label=(\alph*)]
        \item
        \label{theorem:one-stable-a} 
        For every \(t\geq0\), there are a radius \(R(t)>0\) and a function
        \(f_t\) whose radial graph over \(\partial B_{R(t)}(x_0)\) is
        \(\partial\Omega_1(t)\), with \(R(0)=R\) and
        \[
            \|f_t\|_{C^{0,1}(\partial B_{R(t)}(x_0))}
            \leq C\|f_0\|_{C^{0,1}(\partial B_R(x_0))}.
        \]
    
        \item
        \label{theorem:one-stable-b} 
        If \(d\in\{2,3\}\), there is a finite \(T\geq0\) such that
        \(\Omega_i(t)=\varnothing\) for every \(i=2,\ldots,n\) and \(t\geq T\).
    \end{enumerate}
\end{theorem}

The key technical input of the above theorems 
is the component-wise preservation of certain symmetries, 
called ``reflection properties'', 
in approximate solutions to \eqref{eq:vpmcf}. 
These symmetries are defined precisely in Section \ref{sec:geometry},
and their preservation in the flow is proven 
    in Section \ref{sec:approximate}. 
The set of all reflection properties of a set 
    serves as a proxy for sphericity 
    (see Theorem \ref{theorem:reflection-iff-lipschitz}). 
    
    These reflection properties are related to the notion of
\(\rho\)-reflection introduced by Feldman and Kim
\cite{feldman2014dynamic}.
Their preservation has been established for viscosity solutions
\cite{kim2020mean, Kim2020star, kim2021volume}.
For anisotropic flat flows, Kim and Kwon \cite{kim2024area}
proved a corresponding preservation result under a stronger
reflection condition and the assumption that the initial set
is \(C^1\) near the reflecting hyperplane.
Following their approach, we prove that the stronger property
\(\mathcal{R}'(H)\) is preserved component-wise along approximate
flat flows for separated pieces in dimensions \(2\leq d\leq7\),
without this regularity assumption;
see Proposition~\ref{prop:ef-split-reflect}.
This component-wise preservation yields the separation and
stability results for the limiting flat flows.

Taking this on faith, 
the arguments for the above are straightforward. 
In Theorem \ref{theorem:separation}, 
if any piece \(\Omega _i\) is to grow large 
while retaining its reflection properties, 
it must grow in all directions at once and become nearly spherical. 
The mass constraint then prevents it from growing too large 
and interfering with the evolution of other pieces. 
In Theorem \ref{theorem:one-stable}, 
the ordering coupled with the mass constraint 
prevents the largest piece from becoming too small or disappearing;
the preserved reflection properties 
then maintain closeness to a sphere. 

In the absence of smaller pieces, 
i.e. when the initial set itself is a small radial graph 
over some sphere, 
we can also strengthen the above stability 
and obtain exponential convergence to some nearby sphere. 

\begin{theorem}
\label{theorem:expo}
    Let \(2\leq d\leq7\) and \(m>0\). 
    There exists \(\epsilon_0=\epsilon_0(d,m)>0\) 
        with the following property.
    Let \(\Omega(0)\subseteq\mathbb R^d\) be 
        a bounded set of finite perimeter
    with \(|\Omega(0)|=m\). 
    Suppose that \(\partial\Omega(0)\) is the radial graph 
    of \(f_{\mathrm{init}}\) over \(\partial B_{R_0}(x_0)\), 
    where
    \[
        \|f_{\mathrm{init}}\|_{C^{0,1}(\partial B_{R_0}(x_0))}
        \leq\epsilon_0.
    \]
    Then every flat flow \(\Omega(t)\) 
    starting from \(\Omega(0)\) admits a fixed ball
    \(B_\infty\) of mass \(m\) such that, for every \(t\geq0\), 
    \(\partial\Omega(t)\) is the radial graph 
    of a function \(f_t\) over \(\partial B_\infty\).
    These graphs satisfy
    \begin{align}
    \label{eq:lipschitz-bounded}
        \|f_t\|_{C^{0,1}(\partial B_\infty)}&\leq C,\\
    \label{eq:h1-expo}
        \|f_t\|_{H^1(\partial B_\infty)}&\leq Ce^{-t/C}
    \end{align}
    for all \(t\geq0\). 
    Moreover, for every \(0\leq\alpha<1\) and \(t \geq 0\),
    \begin{equation}
    \label{eq:calpha-expo}
        \|f_t\|_{C^{0,\alpha}(\partial B_\infty)}
        \leq C_\alpha e^{-t/C_\alpha}.
    \end{equation}
    Here \(C=C(d,m)>0\) and \(C_\alpha=C_\alpha(d,m)>0\) 
    are independent of the chosen flat flow.
\end{theorem}

For smooth, closed, uniformly convex initial hypersurfaces
in dimensions \(d\geq3\),
Huisken \cite{huisken1987vpmcf}
proved global existence and smooth exponential convergence
to a sphere.
During the preparation of this manuscript, 
the authors found the recent work 
of Cabezas-Rivas and Sinestrari \cite{cabezasrivas2026stability},
which proves a stronger version of the above theorem. 
Their result assumes the same initial perturbations of spheres,
but does not have a dimension constraint 
and shows exponential convergence in all smooth norms. 
Nevertheless, 
our proofs are fundamentally distinct, 
and we highlight the applicability 
of component-wise preserved reflection properties 
to flat flow solutions of \eqref{eq:vpmcf}; 
we anticipate that the stability results here 
can be generalised 
to assumptions of Theorem \ref{theorem:one-stable}, for instance. 

At the discrete level, Morini, Ponsiglione, and Spadaro
\cite{morini2020} proved exponential convergence to a finite
union of disjoint balls of equal volume.
Their result concerns a minimising movement scheme
with an exact volume constraint and a fixed time step.

The relation between weak and classical solutions
has also been studied.
For initial sets with \(C^{1,1}\) boundary,
Julin and Niinikoski \cite{julin2024consistency}
proved that every flat flow agrees with the classical solution
for as long as the latter exists.
In a distributional setting,
Laux \cite{laux2024weak}
established a relative-entropy stability estimate
and weak--strong uniqueness.

Section \ref{sec:preliminary} introduces the flat-flow scheme 
and its basic estimates. 
Section \ref{sec:geometry} characterises 
small Lipschitz radial graphs through reflection properties.
We remark that proofs of theorems \ref{theorem:one-stable} 
and \ref{theorem:expo} rely inextricably on this section; 
the methods here are not sensitive enough 
to track rougher perturbations in the initial data 
such as \(C ^{0, \alpha }\) graphs, 
nor does it allow us to strengthen the mode of convergence 
without another input. 

Section \ref{sec:approximate} proves 
that the component-wise reflection properties 
    from the preceeding section 
and the ordering \(\prec\)
are preserved by approximate flat flows. 
This is passed to the limiting flat flow 
    in Section \ref{sec:mainproofs} 
to prove Theorem \ref{theorem:separation}, 
Proposition \ref{prop:preserved-order}, 
and Theorem \ref{theorem:one-stable}. 
Finally, the quantitative flat flow convergence 
Theorem \ref{theorem:expo} is proven in Section \ref{sec:exponential}.
We highlight here in particular 
the confluence of symmetry and stability in the proof. 

\subsection{Acknowledgements}
The authors thank Inwon Kim for helpful comments on the manuscript and her support throughout the project. They also thank Eric Kim for valuable discussions during the early stages of the project. DK is partially supported by the National Research Foundation of Korea (NRF) grant funded by the Korea government (MSIT) (No. RS-2023-00252516, No. RS-2024-00408003,  No. RS-2026-25488663, and No. RS-2026-25613008), the POSCO Science Fellowship of POSCO TJ Park Foundation, and the Korea Institute for Advanced Study. This research was supported by the Yonsei University Research Fund of 2026-22-0251. 
HL is partially supported by the U.S. National Science Foundation (NSF) (No. DMS-2452649).

\subsection{AI Usage Disclosure} 

This collaboration started in Spring 2025, 
and all text in this document was human-written. 
AI was consulted for proofreading during preliminary drafts. It was also used to polish the manuscript, and correct typos.
In particular, 
it suggested a very efficient proof 
of Theorem \ref{theorem:reflection-iff-lipschitz} 
that avoided tedious Taylor series computations, 
which was adapted in this version; 
it pointed out mathematical oversights in a previous version 
    of Section \ref{sec:approximate} and it was also used in obtaining a short proof
of Lemma \ref{lem:equal-sdist}.
AI suggested the main strategy followed 
    in Subsection \ref{subsec:reflect-preserve}; 
and it pointed out a significant error 
    in a previous version of Section \ref{sec:exponential}. 
\section{Background and Preliminaries} 
\label{sec:preliminary} 

Throughout the manuscript, we use standard notation and terminology 
for sets of finite perimeter, 
with some notation adopted from \cite{maggi2012}. 
For \(x\in \mathbb{R}^d\), 
we write \(x_i\) for its \(i\)-th coordinate. 

For a set $S\subseteq \mathbb{R}^d$, 
we define the signed distance to $S$ as 
\begin{equation} 
\label{eq:sdist-def} 
    \sdist(x, S) := 
    \begin{cases} 
        \dist(x, \partial S) & x \notin S, \\ 
        -\dist(x, \partial S) & x \in S. 
    \end{cases}
\end{equation}
We use the convention 
\(\dist \left( x, \varnothing \right) = +\infty\). 
For a measurable set $S\subseteq \mathbb{R}^d$ 
we define its perimeter by 
\begin{equation}
\label{eq:per-def}
    \Per(S)
    :=
    \sup \left\{
        \int_S \Div \varphi \, dx
        :
        \varphi \in C_c^1(\mathbb{R}^d;\mathbb{R}^d),
        \ \|\varphi\|_{L^\infty} \leq 1
    \right\}.
\end{equation}
We say $S$ is a set of finite perimeter 
whenever $\Per(S) < + \infty$. 

Let \(S\subseteq \mathbb{R}^d\) be any set of finite perimeter.
By De Giorgi's structure theorem \cite[Theorem 15.9]{maggi2012}, 
one may identify the reduced boundary 
    \(\partial^* S\subseteq \partial S\) 
and an outward normal vector \(\nu _S(x)\) on \(\partial^*S\) 
so that one has 
\[
	\int _{S}\Div \varphi \ dx = 
    \int _{\partial^*S} \varphi \cdot \nu _S\ d \mathcal{H} ^{d-1}
\]
for every \(\varphi \in 
    C _{c}^{1} \left( \mathbb{R}^d; \mathbb{R}^d \right)\).

While \(\partial^*S\) is typically distinct from 
    the topological boundary of \(S\), 
it is always possible to rectify this discrepancy 
by modifying \(S\) on a set of measure zero --- 
this operation changes 
neither the perimeter nor the measure \(\mu _S\), 
hence it does not affect \(\partial^*S\) either. 

More precisely, 
there always exists a Borel set \(S'\) 
so that \(S = S'\) almost everywhere 
and \(\overline{\partial^*S'} = \partial S'\) --- 
see \cite[Proposition 12.19]{maggi2012}. 
The points of \((S')^\circ\) are exactly the Lebesgue points of S; 
points of \(\partial S'\) are the \(x\in \mathbb{R}^d\) 
such that \(0 < \left\lvert S\cap B_r(x) \right\rvert 
    < \left\lvert B_r(x) \right\rvert\)
for all \(r > 0\). 
We will henceforth always identify \(S\) with \(S'\). 
We belabour this point because the main results outlined 
in the introduction are pointwise in nature, 
and some of these characterise the behaviour 
    of the topological boundaries of sets of finite perimeter.

The following definition is a variant 
of the minimising movement scheme 
    for the standard mean curvature flow in \cite{ATW1993}, 
adapted to the VPMCF by \cite{mugnai2016}. 
One can interpret it as a natural time discretisation 
    of \eqref{eq:vpmcf} as a gradient flow or gradient descent 
    of \(\Per\) in an \(L^2\) sense. 
A small time step \(h\) is chosen 
and one performs (loosely) the implicit Euler method 
    via minimisation. 

\begin{definition} 
\label{def:approx-flat-flow} 
    Given two sets of finite perimeter 
        $E, F \subseteq \mathbb{R}^d$, 
    a mass \(m > 0\), and a positive time step \(h > 0\), 
    we define the energy functional 
    \begin{equation} 
    \label{eq:functional} 
        \mathcal{F}_h(E, F) = 
            \Per(E) + 
            \frac{1}{h} \int _{E \Delta F}
                \dist (x, \partial F) dx + 
            \frac{1}{\sqrt h} \left\lvert 
                \left\lvert E \right\rvert - m 
            \right\rvert.
    \end{equation}

    Let $\Omega(0) \subseteq \mathbb{R}^d$ 
    be a bounded set of finite perimeter 
    with mass \(\left\lvert \Omega (0) \right\rvert= m\). 
    Define $\Omega ^{h, 0} := \Omega(0)$ and recursively 
    \begin{equation} 
    \label{eq:approx-flat-flow-def} 
        \Omega^{h, k+1} \in \argmin _{\Omega\subseteq \mathbb{R}^d} 
        \mathcal{F}_h\left( \Omega, \Omega ^{h, k} \right).
    \end{equation}
    For $t \geq 0$, we denote 
    \begin{align*} 
        \Omega ^{h}(t) := \Omega ^{h, k}
        && \textrm{whenever} && 
        t \in \left[ kh, (k+1)h \right).
    \end{align*}
    Both the sequence 
        $\left( \Omega ^{h, k} \right) _{k\in \mathbb{N}}$ 
    and the set-valued function $\Omega ^{h}(t)$ on $[0, \infty)$ 
    are called ``approximate flat flows'' of \eqref{eq:vpmcf}. 

    A ``flat flow'' $\Omega(t)$ of \eqref{eq:vpmcf} 
    is any pointwise-in-time and $L^1$-in-space limit 
    of $\Omega^h(t)$ along a sequence of time steps $h \to 0$. 
\end{definition}

By standard techniques in the calculus of variations, 
the minimisers in \eqref{eq:approx-flat-flow-def} always exist, 
though they may not necessarily be unique. 
We remark that subtracting \(\frac{1}{h}\int_{\Omega ^{h,k}} 
        \dist \left( x, \partial \Omega ^{h,k} \right)\ dx\)
    from \(\mathcal{F}_h \left( \Omega , \Omega ^{h,k} \right)\) 
    in \eqref{eq:approx-flat-flow-def} 
    does not change the set of minimisers. 
Thus one has equivalently to \eqref{eq:approx-flat-flow-def} 
\[
	\Omega ^{h, k+1} \in \argmin _{\Omega \subseteq \mathbb{R}^d} 
    \left( 
    	\Per \left( \Omega \right) + 
        \frac{1}{h}\int_ \Omega  
            \sdist \left( x, \Omega ^{h,k} \right)\ dx+
        \frac{1}{\sqrt h} \left\lvert 
        	\left\lvert \Omega  \right\rvert - m \right\rvert
    \right).
\]
We will henceforth use both minimality properties interchangeably. 

Let us now collect a few basic facts about the unary functional 
    $\mathcal{F}_h(\cdot, F)$ --- 
we can view \eqref{eq:approx-flat-flow-def} 
as the infimisation of this functional. 
These are primarily used in Section \ref{sec:approximate}, 
where we analyse the preservation of certain properties 
under these approximate flat flows. 

\begin{prop}[\cite{mugnai2016}, Proposition 3.2.1]
\label{prop:small-step}
    For every dimension $d$, 
    there exists an absolute constant $\gamma _d$ 
    such that for any bounded set of finite perimeter 
    $F \subseteq \mathbb{R}^d$ 
    and any $E\in \argmin \mathcal{F}_h(\cdot, F)$, 
    $$\sup _{x\in E \Delta F} 
        \left\lvert \sdist(x, F)\right\rvert 
    	\leq \gamma _d \cdot \sqrt h.$$
\end{prop}

\begin{prop}[\cite{mugnai2016}, Lemma 3.7]
\label{prop:el-discrete} 
    If $F\subseteq \mathbb{R}^d$ is a bounded set of finite perimeter 
    and \(E\in \argmin _{E\subseteq \mathbb{R}^d}
        \mathcal{F}_h(\cdot, F)\), 
    one has for every vector field 
    $\Phi \in C _{c}^{1}\left( \mathbb{R}^d; \mathbb{R}^d \right)$ 
    \begin{align} 
    \label{eq:el-discrete} 
        \int _{\partial^* E} \left( 
            \Div _T(\Phi ) + 
            \frac{1}{h}\sdist(x, F) \Phi (x) \cdot 
                \nu _{E}(x)
        \right) d \mathcal{H} ^{d-1}(x) 
        = \lambda \int _{\partial^* E} \Phi (x) \cdot 
            \nu _{E}(x) d \mathcal{H} ^{d-1}(x), 
    \end{align}
    where $\lambda $ is a real constant.
\end{prop}

The above expresses a weak equation involving the mean curvature 
of $\partial^* E$. 
When $\partial E$ is sufficiently regular, 
in particular when $2 \leq d \leq 7$ 
(cf. Proposition \ref{prop:minimiser-regular}), 
one has that 
$$\int _{\partial E} \Div _T(\Phi ) d \mathcal{H} ^{d-1}(x) 
	= \int _{\partial E} H _{\partial E}(x) 
        \Phi (x) \cdot \nu _{\partial E}(x)d \mathcal{H} ^{d-1}(x)$$
for any $\Phi \in C _{c}^{1}\left( \mathbb{R}^d; \mathbb{R}^d \right)$. 
Rewriting \eqref{eq:el-discrete} using this and rearranging yields 
\begin{equation} 
\label{eq:weak-el} 
	\int _{\partial E } \left( 
        H _{\partial E}(x) + \frac{1}{h}\sdist(x, F) - \lambda 
    \right) \Phi (x) \cdot \nu _{\partial E}(x) d \mathcal{H} ^{d-1}(x) 
    = 0
\end{equation}
for every $\Phi \in 
    C _{c}^{1} \left( \mathbb{R}^d; \mathbb{R}^d \right)$.
Thus one has pointwise 
\begin{equation} 
\label{eq:pointwise-discrete-el} 
    \frac{1}{h}\sdist(x, F) = - H _{\partial E}(x) + \lambda. 
\end{equation}
Using $\nu_{\partial E}(x)$ as a test function 
(handling the lack of regularity with a standard density argument)
one therefore finds the expression 
\begin{equation} 
\label{eq:discrete-lambda}
    \lambda = \frac{1}{\mathcal{H} ^{d-1}(\partial E)} 
    	\int _{\partial E} \left( 
        	H _{\partial E}(x) + \frac{1}{h}\sdist(x, F) 
        \right) d \mathcal{H} ^{d-1}(x).
\end{equation}
We note the similarity of this Euler-Lagrange equation
and the ``Lagrange multiplier'' 
in the evolution law \eqref{eq:vpmcf}. 

\begin{prop}
\label{prop:minimiser-regular}
    Let \(d\geq2\), \(h>0\), 
    let \(F\subseteq\mathbb R^d\) be a bounded
    set of finite perimeter, 
    and let \(E\in\argmin \mathcal{F}_h(\cdot, F)\). 
    Then \(\partial^* E\) is locally a 
    \(C^{2,\alpha}\) hypersurface for every \(\alpha\in(0,1)\).
    The singular set \(\Sigma=\partial E\setminus\partial^*E\) 
    is closed, is empty when \(2\leq d\leq7\), 
    and satisfies
    \(\dim_{\mathcal H}\Sigma\leq d-8\) when \(d\geq8\).
\end{prop}

\begin{proof}
    We first apply the regularity theory 
    for local almost-minimisers of perimeter.
    For a bounded open set \(U\) 
    and a finite-perimeter competitor \(G\) with
    \(E\mathbin\Delta G\Subset U\), minimality gives
    \[
        \Per(E)\leq\Per(G)
        +\left(\frac{\|\sdist(\cdot,F)\|_{L^\infty(U)}}h
                    +\frac1{\sqrt h}\right)|E\mathbin\Delta G|.
    \]
    Thus \(E\) is locally 
    a \(\left(\Lambda,r_0\right)\)-minimiser of perimeter.
    By \cite[Theorems 26.5 and 28.1]{maggi2012},
    \(\partial^*E\) is relatively open in \(\partial E\)
    and locally \(C^{1,\gamma}\) for every \(\gamma\in(0,1/2)\), 
    and \(\Sigma\) has the asserted dimension bounds.

    To obtain \(C^{2,\alpha}\) regularity, 
    first variations give the weak
    mean-curvature equation with forcing
    \(\lambda-h^{-1}\sdist(\cdot,F)\), 
    where \(\lambda\) is constant;
    see Proposition \ref{prop:el-discrete}. 
    Since the signed distance is Lipschitz, 
    elliptic regularity for the local
    graph equation gives \(C^{2,\alpha}\) regularity 
    for every \(\alpha\in(0,1)\).
\end{proof}

The above justifies the identification 
of \(\partial^*E\) with \(\partial E\), 
at least in the context of flat flows; 
we shall henceforth use the two interchangeably. 

\section{A Geometric Characterisation of Small Lipschitz Graphs} 
\label{sec:geometry} 

The goal of this section is to develop some geometric properties
for a set \(S\subseteq \mathbb{R}^d\)
that are equivalent to being 
    a small \(C ^{0,1} \) graph over a sphere, 
    i.e., being nearly spherical. 
We apply these in Section \ref{sec:approximate} 
as a proxy for sphericity 
and deduce that several key properties are preserved 
by the approximate flat flows; 
we also apply them in Section \ref{sec:exponential} 
to control the movement of barycentres.

\begin{definition} 
    Given a nonzero vector \(v\in \mathbb{R}^d\) 
    and any \(x_0 \in \mathbb R^d\), 
    we define the hyperplane 
    \[
        H_{v, x_0} := \left\lbrace 
            x\in \mathbb{R}^d : 
            \left\langle x-x_0, v \right\rangle = 0
        \right\rbrace,
    \]
    and the open half-spaces 
    \begin{align*} 
        H_{v, x_0}^+ := \left\lbrace 
        	x\in \mathbb{R}^d : 
            \left\langle x-x_0, v \right\rangle > 0 
        \right\rbrace 
        && \textrm{and} && 
        H_{v, x_0}^- := \left\lbrace 
        	x\in \mathbb{R}^d : 
            \left\langle x - x_0, v \right\rangle < 0
        \right\rbrace.
    \end{align*}
    Finally, given a hyperplane \(H\), 
    we write \(\Psi _H : \mathbb{R}^d \to \mathbb{R}^d\) 
    for the reflection across \(H\). 
\end{definition}  

We will sometimes write \(H\), \(H^+\), and \(H^-\)
    when \(v\) and \(x_0\) are clear from context. 

\begin{definition} 
\label{def:reflection}
    Let \(S\subseteq \mathbb{R}^d\)  
    and \(H_{v, x_0}\) a hyperplane in $\mathbb{R}^d$. 
    We say \(S\) satisfies \(\mathcal{R} \left( H_{v, x_0} \right)\) 
    if 
    \begin{equation} 
    \label{eq:reflection} 
        \Psi _{H_{v, x_0}}\left( H_{v, x_0}^+\cap S\right)
            \subseteq H_{v, x_0}^-\cap \overline{S}.
    \end{equation}
    We say \(S\) satisfies 
    \(\mathcal{R}'\left( H_{v, x_0} \right)\) if 
    \begin{equation} 
    \label{eq:strict-reflection}    
        \Psi _{H_{v, x_0}} 
        \left( H_{v, x_0}^+ \cap \overline{S} \right) \subseteq 
        	H_{v, x_0}^- \cap S^\circ.
    \end{equation}
    Finally, 
    given a bounded subset \(K\subseteq \mathbb{R}^d\), 
    we say \(S\) satisfies \(\mathcal{R} \left[ K \right]\) 
    (resp. satisfies \(\mathcal{R}' \left[ K \right]\)) 
    if \(S\) satisfies \(\mathcal{R}\left( H_{v, x_0} \right)\) 
        (resp. \(\mathcal{R}' \left( H_{v, x_0} \right)\)) 
    whenever \(H_{v, x_0}^- \supseteq K\). 
\end{definition}

Note that for any set \(S\) and any hyperplane \(H\), 
\(S\) having \(\mathcal{R}'(H)\) implies 
that \(S\) has \(\mathcal{R}(H)\). 

We will sometimes informally refer to $\mathcal{R}(H)$ 
as a reflection property for exposition. 
Note that if \(S\subseteq K\), 
then \(S\) satisfies \(\mathcal{R}' \left[ K \right]\) trivially. 
The inclusions \eqref{eq:reflection} 
and \eqref{eq:strict-reflection} hold 
since \(H^+\cap S = H^+\cap \partial S = \varnothing\) 
when \(H^-\supseteq K\supseteq S\). 

It turns out that having many reflection symmetries 
is a rather rigid geometric condition, 
and one can sometimes deduce the small Lipschitz norm 
from the condition \(\mathcal{R} \left[ K \right]\) 
when \(K\) is chosen well. 
In fact, up to some harmless constant factors, 
we will show that these are equivalent, 
and this is the main result of this section. 

\begin{theorem} 
\label{theorem:reflection-iff-lipschitz}
    There are positive absolute constants $C_1$ and $C_2$  
    so that the following statements hold.
    \begin{enumerate}
    \item 
    Suppose $S\subseteq\mathbb R^d$ is bounded, 
    and suppose \(x_0 \in \mathbb{R}^d\), \(r_0 > 0\) 
    such that \(S\supseteq B _{2r_0}\left( x_0 \right)\) 
    and \(S\) has 
    \(\mathcal{R} \left[ B _{r_0}\left( x_0 \right) \right]\).
    Then for some \(R > 0\), 
    \(\partial S\) is the graph of a Lipschitz function \(f\) 
    over \(\partial B_R \left( x_0 \right)\) 
    with \(\left\lVert f \right\rVert_\infty \leq r_0\) 
    and with Lipschitz constant \(\leq C_1 \frac{r_0}{R}\).
    
    \item
    Conversely, suppose \(R \geq 3r_0 > 0\), \(x_0\in \mathbb{R}^d\),
    and \(f : \partial B_R\left( x_0 \right) \to \mathbb{R}\) 
    satisfies \(\left\lVert f \right\rVert_\infty \leq r_0\) 
    and has Lipschitz constant \(\leq C_2 \frac{r_0}{R}\).
    Suppose \(S\) is a bounded set with nonempty interior 
    whose boundary is the graph of \(f\) 
    over \(\partial B_R \left( x_0 \right)\). 
    Then \(S\) has 
    \(\mathcal{R}' \left[ B _{r_0}\left( x_0 \right) \right]\), 
    and in particular 
    \(\mathcal{R} \left[ B _{r_0}\left( x_0 \right) \right]\). 
    \end{enumerate}
\end{theorem}

The assumption that \(S\supseteq B _{2r_0}\left( x_0 \right)\) 
is necessary to ensure \(\partial S\) is graphical; 
it can be verified visually that the annulus
\[
	\left\lbrace 
        x : 
        \frac{9}{10} < \left\lVert x \right\rVert < \frac{101}{100}
    \right\rbrace
\]
has \(\mathcal{R}'\left[ B_1(0) \right]\) 
yet fails to have a graphical boundary. 
However, qualitatively the only way for \(S\) to fail 
to have a graphical boundary is 
if \(\partial S\setminus B_r\left( x_0 \right)\) 
is already very close to \(\partial B_r \left( x_0 \right)\), 
as in the above example. 
We therefore replace the ``global'' assumption on \(\partial S\)
in the preceeding theorem 
with a much weaker and practically much more convenient 
``pointwise'' assuption as follows: 

\begin{prop} 
\label{prop:area-bound} 
    Let $x_0 \in \mathbb{R}^d$, and $r > 0$. 
    Suppose $S\subseteq \mathbb{R}^d$ is a bounded set 
    that satisfies 
    $\mathcal{R} \left[ B_r\left( x_0 \right) \right]$. 
    Suppose 
    $\sup _{x\in \partial S} \left\lVert x - x_0 \right\rVert \geq R$ 
    for some $R > 2r$.  
    Then, \(S\supseteq B_{R-2r} \left( x_0 \right)\), 
    and in particular, one has the lower bound 
    \begin{equation} 
    \label{eq:area-bound}
        \left\lvert S \right\rvert 
            \geq \omega _d \left( R - 2r \right)^d,
    \end{equation}
    where $\omega _d$ is the volume of a ball of radius $1$ 
    in $\mathbb{R}^d$. 
    Consequently, 
    $S \subseteq \overline{B_R(x_0)}$ 
    for $R = (|S|/\omega _d)^{1/d} + 2r$.
\end{prop}

In practice, we will often apply 
Theorem \ref{theorem:reflection-iff-lipschitz} 
in conjunction with Proposition \ref{prop:area-bound}, 
using the latter to verify the containment 
$S\supseteq B_{2r_0}\left(x_0\right)$ 
and the former to deduce the graphicality 
of $\partial S$ and a Lipschitz bound. 
We will postpone their proofs until the end of the section. 

Although the second conclusion of the preceding proposition 
    may appear natural, 
it plays an essential role in the subsequent analysis. 
We later prove that the property $\mathcal{R}[\cdot]$ 
    is preserved over time; 
see Proposition \ref{prop:ef-split-reflect}
    \ref{prop:ef-reflection}.
Together with the above proposition, 
this preservation property yields 
    the uniform-in-time boundedness 
    established in Theorem~\ref{theorem:discrete-order}, 
the main result of Section~\ref{sec:approximate}.

We begin with an elementary consequence of the reflection property. 

\begin{lem} 
\label{lem:bisector}
    Let \(x_0\in \mathbb{R}^d\), \(r > 0\), 
    and suppose \(S\subseteq \mathbb{R}^d\) satisfies 
    \(\mathcal{R} \left[ B_r \left( x_0 \right) \right]\). 
    If \(p\in S\) and \(q\notin S\), then 
    \begin{equation}
    \label{eq:bisector}
        \left\lvert p - x_0 \right\rvert^2 
        - \left\lvert q - x_0 \right\rvert^2 
        \leq 2r \left\lvert p - q \right\rvert.
    \end{equation}
\end{lem}

\begin{proof}
    We may assume that \(x_0 = 0\). 
    The inequality \eqref{eq:bisector} is immediate 
        if \(|p| \leq |q|\); 
    suppose therefore that \(|p| > |q|\), and let 
    \(H := H_{p - q,\, (p+q)/2}\) 
    be the perpendicular bisector of \(p\) and \(q\). 
    Then \(\Psi_H(p) = q\), 
    and \(p \in H^+\) since 
    \(\left\langle p - \tfrac12(p+q), p - q \right\rangle 
        = \tfrac12 |p-q|^2 > 0\), 
    while \(0 \in H^-\) since 
    \(\left\langle -\tfrac12(p+q), p - q \right\rangle 
        = -\tfrac12\left( |p|^2 - |q|^2 \right) < 0\). 
    The distance from \(0\) to \(H\) is 
    \(\left( |p|^2 - |q|^2 \right) / \left( 2|p - q| \right)\). 
    If this distance were at least \(r\), 
    we would have \(H^- \supseteq B_r(0)\), 
    and \(\mathcal{R}(H)\) would give \(q = \Psi_H(p) \in S\), 
    a contradiction. 
    Hence \(|p|^2 - |q|^2 < 2r|p - q|\). 
\end{proof}

This lemma implies both 
Theorem \ref{theorem:reflection-iff-lipschitz} 
and Proposition \ref{prop:area-bound}. 
Given \(p\in \partial S\), 
the condition \eqref{eq:bisector} on points \(q\notin S\) 
is equivalent to a tear-shaped inner barrier for \(S\).  
This is in turn equivalent 
to an inner cone condition on \(\partial S\). 
Instead of describing these barriers explicitly, though, 
one can prove first the graphicality of \(\partial S\) 
and then the Lipschitz equivalence 
directly from \eqref{eq:bisector}. 

\begin{lem} 
\label{lem:reflection-graphical} 
    Let \(x_0 \in \mathbb{R}^d\), \(r > 0\). 
    Suppose \(S\subseteq \mathbb{R}^d\) 
    is a bounded set that satisfies 
    \(\mathcal{R} \left[ B_r\left( x_0 \right) \right]\) 
    and \(B_r\left( x_0 \right) \ssubset S\). 
    Then there is a function 
    \(f_S : \mathbb{S} ^{d-1}\to (r,\infty)\) such that 
    \[
    	\overline{S} = \left\lbrace 
            x_0 + t \xi : \xi \in \mathbb{S} ^{d-1}, 
            	0 \leq t \leq f_S(\xi )
        \right\rbrace.
    \]
\end{lem} 

\begin{proof} 
    Suppose \(\xi \in \mathbb{S}^{d-1}\). 
    Our aim is to show that 
    \[
        S (\xi ) := \left\lbrace 
        	t \geq 0 : x_0 + t \xi \in S
        \right\rbrace 
    \]
    is a bounded interval. 
    
    Suppose \(t\in S(\xi )\) and \(t > r\); 
    such a \(t\) exists because \(B_r\left( x_0 \right)\ssubset S\).
    Consider the affine subspace 
    \(H := H _{\xi , x_0 + (t - \epsilon ) \xi }\) 
    for \(0 < \epsilon < t - r\). 
    Since \(x_0 + t \xi \in S\cap H^+\) 
    and \(H^- \supseteq B_r \left( x_0 \right)\), 
    it follows that \(
        \Psi _H \left( x_0 + t \xi  \right)
            = x_0 + (t - 2 \epsilon ) \xi \in S
    \).  In particular, by varying \(\epsilon\), 
    \([r, t)\subseteq S(\xi )\), 
    and from this it follows that \(S(\xi )\) is an interval. 
    Finally, simply take \(f_S(\xi ) = \sup S(\xi ).\)
\end{proof}

This proof amounts to saying, 
given a point \(x_0 + t \xi\in \partial S\), 
we can deduce that \(\partial S\) is graphical 
by applying \(\mathcal{R}(H)\) to only the hyperplanes \(H\) 
that are orthogonal to \(\xi \).
Applying the ``bisector'' argument 
of Lemma \ref{lem:bisector} then provides 
a global Lipschitz bound on the graph parameterisation.  

\begin{lem} 
\label{lem:sphere-lipschitz}
    Let \(d, x_0, r, S, f_S\) be as in 
    Lemma \ref{lem:reflection-graphical}. 
    Suppose \(\inf f_S \geq r' > r\). 
    Then, for any \(\xi , \eta \in \mathbb{S} ^{d-1}\), 
    \begin{equation} 
    \label{eq:sphere-lipschitz}
        \left\lvert f_S(\xi ) - f_S( \eta ) \right\rvert \leq 
            \frac{rr'}{\sqrt{\left( r' \right)^2-r^2}} 
            \left\lvert \xi - \eta  \right\rvert.
    \end{equation}
\end{lem}

Note that since \(B_r \left( x_0 \right)\ssubset S\) by assumption, 
one has \(r' > r\). 

\begin{proof} 
    Let \(u = f_S(\xi )\), \(v = f_S ( \eta )\), 
    and suppose without loss of generality \(u \geq v\). 
    For any \(\epsilon > 0\), 
    we have \(p = x_0 + (u - \epsilon ) \xi \in S\) 
    while \(q = x_0 + (v + \epsilon ) \eta \notin S\); 
    applying Lemma \ref{lem:bisector} 
    with this choice of \(p\) and \(q\), 
    then sending \(\epsilon \to 0\) yields 
    \begin{equation} 
    \label{eq:bisector-lipschitz}
        u^2 - v^2 \leq 
            2r \left\lvert u \xi - v \eta  \right\rvert.
    \end{equation}
    An elementary calculation shows 
    \(\left\lvert u \xi - v \eta  \right\rvert^2 
    	= (u-v)^2+ uv \left\lvert \xi - \eta  \right\rvert^2\). 
    Squaring both sides of \eqref{eq:bisector-lipschitz} 
    therefore yields 
    \[
        (u-v)^2 (u+v)^2 \leq 
        4r^2 \left( 
            (u-v)^2 + uv \left\lvert \xi - \eta  \right\rvert^2
        \right). 
    \]
    Rearranging and applying the AM-GM inequality then gives 
    \begin{align*} 
        4r^2 uv \left\lvert \xi - \eta  \right\rvert^2
        & \geq (u-v)^2 \left( (u+v)^2 - 4r^2 \right) \\ 
        & \geq (u-v)^2 \left( 4uv - 4r^2 \right); \\ 
        r^2 \left\lvert \xi - \eta  \right\rvert^2
        & \geq (u-v)^2 \left( 1 - \frac{r^2}{uv} \right) \\ 
        & \geq (u-v)^2 
            \left( 1 - \frac{r^2}{\left( r' \right)^2} \right).
    \end{align*}
    \eqref{eq:sphere-lipschitz} follows 
    after taking squareroots.
\end{proof}

Let us now prove Proposition \ref{prop:area-bound}, 
which will be needed in the proof of 
Theorem \ref{theorem:reflection-iff-lipschitz}. 

\begin{proof}[Proof of Proposition \ref{prop:area-bound}.]
    For any \(\epsilon > 0\), 
    take \(p\in S\) so that 
        \(\left\lvert p - x_0 \right\rvert > R - \epsilon \).   
    Suppose there exists \(q\notin S\) such that 
    \(\left\lvert q - x_0 \right\rvert < R - \epsilon - 2r\).
    Then, we have 
    \begin{align*} 
        \left\lvert p-x_0 \right\rvert^2 - 
            \left\lvert q-x_0 \right\rvert^2 
        &= \left( 
        	\left\lvert p-x_0 \right\rvert - 
            \left\lvert q-x_0 \right\rvert
        \right)\left( 
        	\left\lvert p-x_0 \right\rvert + 
            \left\lvert q-x_0 \right\rvert
        \right) \\ 
        & > 2r \left\lvert p-q \right\rvert, 
    \end{align*}
    contradicting Lemma \ref{lem:bisector}. 
    Thus \(S \supseteq B _{R-\epsilon -2r}\left( x_0 \right)\); 
    sending \(\epsilon \to 0\) gives the claim. 
\end{proof}

We are now ready 
to prove Theorem \ref{theorem:reflection-iff-lipschitz}. 

\begin{proof}
[Proof of Theorem \ref{theorem:reflection-iff-lipschitz}]
    Let us assume that \(x_0 = 0\). 

    For (1), 
    we let \(f_S\) be the radial function defined 
    in Lemma \ref{lem:reflection-graphical}; 
    applying Lemma \ref{lem:sphere-lipschitz} 
    with \(r = r_0\) and \(r' = 2r_0\), 
    we have 
    \begin{align} 
    \label{eq:fs-lip}
        \left\lvert f_S(\xi) - f_S(\eta) \right\rvert 
        \leq \frac{2r_0}{\sqrt 3} \left\lvert \xi - \eta \right\rvert 
        && \text{for all } \xi, \eta\in\mathbb{S}^{d-1}. 
    \end{align}
    Applying Proposition \ref{prop:area-bound}, 
    we find that \(\sup f_S - \inf f_S \leq 2r_0\). 
    Thus taking 
    \(R = \frac{1}{2}\left( \sup f_S + \inf f_S \right)\) 
    and \(f\left( R \xi  \right) = f_S(\xi ) - R\) 
    for \(\xi \in \mathbb{S} ^{d-1}\), 
    we find that \(\left\lVert f \right\rVert_\infty \leq r_0\) 
    and that \(f\) has Lipschitz constant at most 
    \(\frac{2r_0}{R\sqrt 3 } = C_1\frac{r_0}{R}\) 
    after rescaling \eqref{eq:fs-lip}. 

    For (2), 
    we define \(f_S(\xi ) = R + f(R \xi )\) 
    for \(\xi \in \mathbb{S} ^{d-1}\). 
    Let \(H\) be any hyperplane 
    such that \(H^- \supseteq B _{r_0} \left( 0 \right)\), 
    and let \(p\in \overline{S}\cap H^+\). 
    Let \(q = \Psi _H(p)\), 
    and suppose for the sake of contradiction 
        that \(q\notin S^\circ\).
    We abbreviate \(u = \left\lvert p \right\rvert\) 
    and \(v = \left\lvert q \right\rvert\). 
    We note that \(u \geq v\), 
    \(u \leq f_S(\xi )\), and \(v \geq f_S(\eta )\). 

    The distance from \(H\) to \(0\) is 
    \(\left(
        \left\lvert p \right\rvert^2- \left\lvert q\right\rvert^2
    \right) / \left( 2 \left\lvert p-q \right\rvert \right)\) 
    and is at least \(r_0\). 
    The Lipschitz assumption 
    \[
        u-v = 
        \left\lvert p \right\rvert- \left\lvert q \right\rvert 
            = \left\lvert f_S(\xi ) - f_S( \eta ) \right\rvert 
            \leq C_2 r_0 \left\lvert \xi - \eta  \right\rvert.
    \]
    Using the identity 
    \(\left\lvert p-q \right\rvert^2 = 
        (u-v)^2 + uv \left\lvert \xi - \eta  \right\rvert^2\), 
    we have \(\left\lvert \xi - \eta  \right\rvert \leq 
    	\frac{1}{\sqrt{uv}} \left\lvert p-q \right\rvert\).
    Together, we conclude that 
    \[
    	2r_0 \left\lvert p-q \right\rvert \leq 
            \left\lvert p \right\rvert^2 - 
                \left\lvert q \right\rvert^2 = 
            (u-v)(u+v) \leq 
            C_2r_0 \frac{u+v}{\sqrt{uv}} 
                \left\lvert p-q \right\rvert.
    \]
    However this means 
    \[
        2 \leq C_2 \left( 
            \sqrt{\frac{u}{v}} + \sqrt{\frac{v}{u}} 
        \right) \leq C_2 \left( \sqrt 2 + 1 \right);
    \]
    taking \(C_2 = \frac{1}{2}\) for instance is a contradiction.
\end{proof}

\section{Approximate Flat Flows} 
\label{sec:approximate}

In this section we prove the discrete analogues 
of Theorem \ref{theorem:separation}, 
Theorem \ref{theorem:one-stable}, 
and Proposition \ref{prop:preserved-order} 
for the approximate flat flows \(\Omega^h(t)\). 
We recollect and state them precisely below.

\begin{theorem} 
\label{theorem:discrete-order} 
    Suppose \(2\leq d\leq7\), and let
    \(\Omega(0)=\Omega_1(0)\sqcup\cdots\sqcup\Omega_n(0)
        \subseteq\mathbb R^d\)
    be a bounded set of finite perimeter. 
    Suppose that there are
    \(x_i\in\mathbb R^d\) and \(r_i>0\) such that
    \(\Omega_i(0)\subseteq B_{r_i}(x_i) 
    	\subseteq \overline{B} _{R_i}\left( x_i \right) \), 
    where we define 
    \begin{equation} 
    \label{eq:well-spaced-explicit}
        R_i := \omega_d ^{-\frac{1}{d}} \left\lvert 
             \Omega (0)\right\rvert ^{\frac{1}{d}} + 4r_i 
    \end{equation}
    for all \(i\), 
    and assume that the balls \(\overline{B}_{R_i}(x_i)\) 
        are pairwise disjoint.
    Let $\Omega^h(t)$ be an approximate flat flow 
    of \eqref{eq:vpmcf} (cf. Definition \ref{def:approx-flat-flow}).

    \begin{enumerate}
        \item 
        If \(h > 0\) is sufficiently small 
            depending on \(d\) and \(r_i\), 
        one has \(\Omega^h(t)=
            \Omega_1^h(t)\sqcup\cdots\sqcup\Omega_n^h(t)\), 
        where \(\Omega _i^h(t) = \Omega ^h(t) 
            \cap \overline{B}_{R_i - r_i}\left( x_i \right)\) 
        for all \(i\). 

        \item 
        Suppose $Q$ witnesses the relation
        $\Omega_i(0) \prec \Omega_j(0)$ for some \(i, j\) 
            (cf. Definition \ref{def:ordering}). 
        Then, if \(h\) is sufficiently small 
            depending on \(Q\) and \(\Omega (0)\), 
        \(Q\) witnesses \(\Omega _i^h(t) \prec \Omega _j^h(t)\)
        for all \(t \geq 0\), and the quantity 
        \begin{equation} 
        \label{eq:flat-flow-order} 
            \dist \left( \partial Q \left( \Omega _i^h(t) \right), 
                \partial \Omega _j^h(t) \right)
        \end{equation}
        is monotone nondecreasing in time. 
    \end{enumerate}
\end{theorem}

Let us remark that the preservation of the ordering \(\prec\)
and the monotonicity of the boundary distances 
can be strengthened to be independent of \(h\). 
However, this complicates the proof manifold, 
and this weaker statement nonetheless sufficies 
for our application to our results about the flat flows. 

\begin{cor}
\label{cor:discrete-biggest}
    Suppose \(2\leq d\leq7\), 
    and let \(\Omega(0)=\Omega_1(0)\sqcup\cdots\sqcup\Omega_n(0)\)
    be as in Theorem~\ref{theorem:discrete-order}, 
    with \(m=|\Omega(0)|>0\).
    Suppose that \(\Omega_1(0)\) is the biggest piece.
    There are positive constants \(\epsilon_0,C,R_-,R_+\), 
    depending only on \(n,d,m\), with the following property.
    If \(\partial\Omega_1(0)\) is the graph of a function \(f\) 
    over \(\partial B_R(x_0)\) and
    \[
        \|f\|_{C^{0,1}(\partial B_R(x_0))}\leq\epsilon\leq\epsilon_0,
    \]
    then for all sufficiently small \(h>0\) and every \(t\geq0\),
    \(\Omega_1^h(t)\) remains the biggest piece of \(\Omega ^h(t)\).
    Define
    \begin{equation}
    \label{eq:reference-radius}
        R^h(t):=\frac12\left(
            \max_{x\in\partial\Omega_1^h(t)}|x-x_0|
            +\min_{x\in\partial\Omega_1^h(t)}|x-x_0|
        \right).
    \end{equation}
    Then \(R_-\leq R^h(t)\leq R_+\), and \(\partial\Omega_1^h(t)\)
    is the graph of a function \(f_t^h\) 
    over \(\partial B_{R^h(t)}(x_0)\) with
    \[
        \|f_t^h\|_{C^{0,1}(\partial B_{R^h(t)}(x_0))}\leq C\epsilon.
    \]
\end{cor}

Both of these theorems hinge upon one critical theoretical input: 
that reflection properties are preserved by the approximate flow, 
i.e. if \(\Omega _i(0)\) has \(\mathcal{R}'(H)\), 
then \(\Omega _i(t)\) will continue to do so 
under our separation assumptions. 
Stated more precisely, 

\begin{prop}
\label{prop:ef-split-reflect}
    Suppose $F = F_1\sqcup \cdots \sqcup F_n\subseteq \mathbb{R}^d$
    is a bounded set of finite perimeter
    and $\dist \left( F_i, F_j \right) > 0$ for all $i \neq j$. 
    \begin{enumerate} 
    \item \label{prop:ef-split} 
        If \(2 \gamma _d \sqrt h < \dist \left( F_i, F_j \right)\)
        for all \(i \neq j\) (where \(\gamma _d\) is the constant 
            from Proposition \ref{prop:small-step}), 
        then every minimiser \(E \in \argmin \mathcal{F}_h(\cdot, F)\)
        admits a decomposition \(E = E_1 \sqcup \cdots\sqcup E_n\), 
        where \(E_i = E \cap 
            \mathcal{N} _{\gamma _d \sqrt h}\left( F_i \right)\)
        for all \(i = 1,\ldots, n\).

    \item \label{prop:ef-reflection}
        Suppose in addition that \(2 \leq d \leq 7\). 
        If \(F_i\) satisfies \(\mathcal{R}'(H)\) 
        for some \(i\) and some hyperplane \(H\), 
        then \(E_i\) also satisfies \(\mathcal{R}'(H)\). 
    \end{enumerate}
\end{prop}

The proof 
of Proposition \ref{prop:ef-split-reflect}(\ref{prop:ef-split})
is an immediate consequence of Proposition \ref{prop:small-step}.
However, the proof of 
Proposition \ref{prop:ef-split-reflect}(\ref{prop:ef-reflection})
is quite subtle and technical. 
Let us therefore first prove the main results of this section, 
taking its validity on faith 
and highlighting the role these reflection properties play 
    throughout the argument; 
we will postpone the proof of 
Proposition \ref{prop:ef-split-reflect}(\ref{prop:ef-reflection})
to the end of this section. 

\subsection{Proofs of Theorem \ref{theorem:discrete-order} 
and Corollary \ref{cor:discrete-biggest}.} 

Before giving the proof of Theorem \ref{theorem:discrete-order}, 
we first establish the stability of the ordering \(\prec\) 
and monotonicity of the distance between boundaries. 

\begin{lem} 
\label{lem:order-preserving} 
    Suppose $2\leq d \leq 7$. 
    Let $F = F_1\sqcup\cdots \sqcup F_n$, \(h>0\) sufficiently small,
    and $E = E_1\sqcup \cdots \sqcup E_n$ as in 
    Proposition \ref{prop:ef-split-reflect}(\ref{prop:ef-split}).
    Suppose $Q : \mathbb{R}^d\to \mathbb{R}^d$ 
    is a rigid motion witnessing $F_2 \prec F_1$, with 
    \[
    	2 \gamma _d \sqrt h < \dist \left( 
            Q \left( \partial F_2 \right), \partial F_1 
        \right).
    \]
    (Here, \(\gamma _d\) is the constant 
        from Proposition \ref{prop:small-step}.) 
    Then $Q$ also witnesses $E_2 \prec E_1$, 
    and moreover 
    \begin{equation} 
    \label{eq:order-preserving} 
    	\dist \left( 
            \partial Q \left( F_2 \right), \partial F_1 
        \right) \leq \dist \left( 
            \partial Q \left( E_2 \right), \partial E_1 
        \right)
    \end{equation}
\end{lem}

\begin{proof} 
    By Proposition \ref{prop:small-step}, 
    we have that \(\partial E_i \subseteq 
        \mathcal{N} _{\gamma _d \sqrt h} \left( \partial F_i \right)\)
    for any \(i\), 
    thus when \(h\) is small enough as in our assumptions, 
    one continues to have \(Q \left( E_2 \right) \subseteq E_1\).

    We grab a pair 
    $x_2 \in \partial Q \left( E_2 \right)$ 
    and $x_1\in \partial E_1$ 
    such that the distance between the two sets 
    is equal to exactly $\left\lvert x_2 - x_1 \right\rvert$. 
    Working in coordinates, 
    we easily see that the outward normal vectors
    at $x_2$ and $x_1$ agree and that 
    $H _{Q \left( \partial E_2 \right)} \left( x_2 \right) 
        \geq H _{\partial E_1} \left( x_1 \right)$. 
    Using the discrete Euler-Lagrange equation 
    \eqref{eq:pointwise-discrete-el}, 
    it follows immediately that 
    \begin{equation}
    \label{eq:sdist-order}
        \sdist \left( x_2, Q \left( F_2 \right) \right)
        	\leq \sdist \left( x_1, F_1 \right).
    \end{equation}
    Finally, 
    by the triangle inequality, \eqref{eq:sdist-order}, 
    and the \(1\)-Lipschitzness 
        of \(\sdist \left( \cdot, F_1 \right)\), 
    \begin{align*} 
        \dist \left( 
            Q \left( \partial F_2 \right), \partial F_1
        \right) 
        & \leq \sdist \left( x_2, Q \left( F_2 \right) \right) - 
            \sdist \left( x_2, F_1 \right) \\ 
        & \leq \sdist \left( x_1, F_1 \right) - 
            \sdist \left( x_2, F_1 \right) \\ 
        & \leq \left\lvert x_1 - x_2 \right\rvert \\ 
        &= \dist \left( 
        	Q \left( \partial E_2 \right), \partial E_1 
        \right). 
    \end{align*}
\end{proof}

\begin{proof}[Proof of Theorem \ref{theorem:discrete-order}]
Let \(2 \leq d \leq 7\). 
We suppose 
    \(\Omega (0) = \Omega _1(0) \sqcup\cdots\sqcup \Omega _n(0)\)
with the separation assumptions 
    of Theorem \ref{theorem:discrete-order}.
We will prove that for any \(h > 0 \) sufficiently small 
and for each \(k\in \mathbb{N}\), 
\begin{enumerate}[label=(H\arabic*)] 
    \item \label{hyp:barrier} 
    \(\Omega ^{h, k} = 
        \Omega ^{h, k}_1 \sqcup\cdots\sqcup \Omega ^{h, k}_n\), 
    where each piece satisfies 
    \(\Omega ^{h, k}_i \subseteq 
        \overline{B} _{R_i-r_i}\left( x_i \right)\) for each \(i\); 

    \item \label{hyp:reflection} 
    \(\Omega ^{h, k}_i\) satisfies 
    \(\mathcal{R}' \left[ B _{r_i}\left( x_i \right) \right]\)
    for every \(i\); 

    \item \label{hyp:order} 
    finally, if \(Q\) witnesses \(\Omega _i(0)\prec \Omega _j(0)\), 
    then \(Q\) also witnesses 
        \(\Omega _i ^{h, k}\prec \Omega _j ^{h, k}\), 
    and moreover one has for \(k \geq 1\) that 
    \[
    	\dist \left( 
        	Q \left( \partial \Omega _i ^{h, k-1} \right),
            \partial \Omega _j ^{h, k-1}
        \right) \leq \dist \left( 
        	Q \left( \partial \Omega _i ^{h, k} \right), 
            \partial \Omega _j ^{h,k} 
        \right).
    \]
\end{enumerate}

We proceed by induction on \(k\). 
All three of the claims are trivially true for \(k = 0\). 
Suppose we know \ref{hyp:barrier}, \ref{hyp:reflection}, 
and \ref{hyp:order} for some \(k-1\); consider \(\Omega ^{h, k}\). 
By Proposition \ref{prop:ef-split-reflect}(\ref{prop:ef-split}), 
one may find \(\Omega ^{h, k} = 
	\Omega ^{h, k}_1\sqcup\cdots\sqcup \Omega ^{h, k}_n\), 
where each \(\Omega ^{h, k}_i \subseteq 
    \mathcal{N} _{\gamma _d \sqrt h}\left( 
        \Omega ^{h, k-1}_i 
    \right)\subseteq B _{R_i - r_i + \gamma _d \sqrt h} 
        \left( x_i \right) \), 
as long as \(\gamma _d \sqrt h < r_i\) for each \(i\) 
so that these engorged balls remain disjoint. 
By Proposition \ref{prop:ef-split-reflect}(\ref{prop:ef-reflection})
and \ref{hyp:reflection} applied to \(\Omega ^{h, k-1}_i\), 
\(\Omega ^{h, k}_i\) has 
    \(\mathcal{R}'\left[ B _{r_i}\left( x_i \right) \right]\)
for every \(i\). 
Lemma \ref{lem:order-preserving} proves \ref{hyp:order}, 
as long as one has 
\[
	2 \gamma _d \sqrt h < \dist \left( 
    	Q \left( \partial \Omega _i(0) \right) \right). 
\]

Suppose that the barrier condition \ref{hyp:barrier} is violated. 
Then we may apply Proposition \ref{prop:area-bound} 
to \(\Omega ^{h, k}_i\) with \(R = R_i - r_i\) and \(r = r_i\); 
\eqref{eq:area-bound} then reads 
\[
    \left\lvert \Omega ^{h, k}_i \right\rvert \geq \left( 
        \left\lvert \Omega (0) \right\rvert ^{\frac{1}{d}} + 
        \omega _d ^{\frac{1}{d}} r_i 
    \right) ^d 
    = \left\lvert \Omega (0) \right\rvert + \epsilon 
\]
for an appropriately chosen \(\epsilon > 0\). 
But then the mass penalty alone forces 
\[
	\mathcal{F}_h \left( \Omega ^{h, k}, \Omega ^{h, k-1} \right)
    \geq \frac{\epsilon }{\sqrt h}
\]
while a simple induction shows 
\begin{equation}
\label{eq:energy-inequality}
    \mathcal{F}_h \left( \Omega ^{h, k}, \Omega ^{h, k-1} \right) 
    \leq \mathcal{F}_h \left( 
        \Omega ^{h,k-1}, \Omega ^{h,k-1} 
    \right) = \Per \left( \Omega ^{h, k-1} \right) + 
        \frac{1}{\sqrt h} \left\lvert 
            \left\lvert \Omega ^{h,k} \right\rvert-m 
        \right\rvert 
    \leq \Per \left( \Omega (0) \right). 
\end{equation}
Together, 
\(\frac{\epsilon }{\sqrt h} \leq \Per \left( \Omega (0) \right)\), 
which cannot happen 
if \(\sqrt h < \frac{1}{\epsilon }\Per \left( \Omega (0) \right)\). 
We conclude \(\Omega ^{h,k}_i \subseteq 
    \overline{B} _{R_i - r_i} \left( x_i \right)\). 

Thus \ref{hyp:barrier}, \ref{hyp:reflection}, and \ref{hyp:order}
all hold for \(\Omega ^{h, k}\), concluding the induction.
\end{proof}

Equipped with the preservation of the ordering 
and of the reflection properties of each piece 
of the approximate flat flows, cf. \ref{hyp:reflection}, 
we may now prove the qualitative stability of balls. 

\begin{proof}[Proof of Corollary \ref{cor:discrete-biggest}] 
    For every \(i = 2, \ldots, n\), 
    let \(Q_i\) witness the relation 
        \(\Omega _i(0) \prec \Omega _1(0)\). 
    Then, for \(h > 0\) sufficiently small, 
    Theorem \ref{theorem:discrete-order} 
    implies that \(Q_i\) witnesses 
    \(\Omega _i^h(t) \prec \Omega _1^h(t)\) 
    for all \(t \geq 0\) and \(i = 2,\ldots, n\), 
    i.e. \(\Omega _1^h(t)\) remains the biggest piece. 

    We therefore have \(\left\lvert \Omega _1^h(t) \right\rvert 
    	\geq \frac{1}{n} \left\lvert \Omega ^h(t) \right\rvert\)   
    for all \(t \geq 0\) by the pigeonhole principle. 
    By the energy inequality argument \eqref{eq:energy-inequality}, 
    we have on the other hand that 
    \begin{align*} 
        \frac{1}{\sqrt h} \left\lvert  
            \left\lvert \Omega ^{h, k} \right\rvert - m 
        \right\rvert 
        & \leq \mathcal{F}_h \left( 
            \Omega ^{h, k}, \Omega ^{h, k-1} 
        \right) \\ 
        & \leq \Per \left( \Omega (0) \right), 
    \end{align*} 
    for any \(k \geq 1\). 
    Thus choosing \(h\) sufficiently small guarantees 
    that \(\frac{m}{2} \leq \left\lvert \Omega ^{h}(t) \right\rvert
    	\leq \frac{3m}{2}\) for all \(t\), 
    and we conclude the lower bound 
    \begin{equation} 
    \label{eq:mass-lb}
        \left\lvert \Omega _1^h(t) \right\rvert \geq \frac{m}{2n} 
    \end{equation}
    for all \(t\). 

    By Theorem \ref{theorem:reflection-iff-lipschitz}, 
    choosing \(r_0 = \max \left( 1, \frac{R}{C_2} \right) \epsilon \)
    yields 
    \begin{equation} 
    \label{eq:biggest-reflection}
        \Omega _1(0) \textrm{ has } 
        \mathcal{R}'\left[ B _{r_0}\left( x_0 \right) \right]
        \textrm{ for all }t \geq 0, 
    \end{equation}
    assuming \(\epsilon < \epsilon _0 < \frac{R}{3}\). 
    Inspecting the proof of Theorem \ref{theorem:discrete-order}, 
    namely the propagation of \ref{hyp:reflection}, 
    we know \(\Omega _1^h(t)\) 
    has \(\mathcal{R}'\left[ B _{r_0}\left( x_0 \right) \right]\) 
    for all \(t \geq 0\). 

    Let 
    \[
    	R_M = \left( \frac{m}{2n \omega _d} \right) ^{\frac{1}{d}}.
    \]
    By \eqref{eq:mass-lb}, we must have 
    \begin{equation} 
    \label{eq:sup-lb}
    	\sup _{x\in \Omega _1^h(t)} \left\lvert x - x_0 \right\rvert
        \geq R_M.
    \end{equation}
    Let us now impose that \(4r_0 < R_M\), 
    which can be arranged by shrinking \(\epsilon _0\). 
    Then Proposition \ref{prop:area-bound} applies, 
    and \(\Omega _1^h(t)\) contains \(B _{2r_0} \left( x_0 \right)\)
    for all \(t \geq 0\). 
    We may therefore apply 
    Theorem \ref{theorem:reflection-iff-lipschitz} again 
    and conclude \(\Omega _1^h(t) \) is the graph 
    of some function \(f^h_t\) 
    over \(\partial B _{R^h(t)} \left( x_0 \right)\) 
    with Lipschitz norm at most 
    \[
    	\frac{C_1}{R} r_0 = 
        \frac{C_1}{R} \max \left( 1, \frac{R}{C_2} \right) \epsilon 
        = C \epsilon .
    \]
    We note that although 
    Theorem \ref{theorem:reflection-iff-lipschitz} 
    does not provide an explicit formula for \(R^h(t)\), 
    we may take it as in Equation \eqref{eq:reference-radius} 
    without affecting the above upper bound 
    by more than a constant factor. 

    Finally, we may take \(R_- = R_M - 2C \epsilon \) 
    by combining \eqref{eq:sup-lb} 
    with the trivial \(L^\infty\) bound. 
    Likewise, 
    since \(\left\lvert \Omega _1^h(t) \right\rvert < \frac{3}{2m}\)
    for any \(t \geq 0\), 
    we know that 
    \[
    	\inf _{x\in \Omega _1^h(t)} \left\lvert x-x_0 \right\rvert
        \leq \left( \frac{3}{2m \omega _d} \right) ^{\frac{1}{d}}, 
    \]
    hence taking 
    \[
    	R_+ = \left( \frac{3}{2m \omega _d} \right) ^{\frac{1}{d}}
            + 2 C \epsilon 
    \]
    will suffice. 
\end{proof}

\subsection{Proof of Proposition \ref{prop:ef-split-reflect}.} 
\label{subsec:reflect-preserve}

For the remainder of this subsection, 
let \(F = F_1\sqcup\cdots \sqcup F_n\) 
and \(E = E_1\sqcup\cdots\sqcup E_n\) 
be as in Proposition \ref{prop:ef-split-reflect}(\ref{prop:ef-split}).

We begin by proving a weaker form 
of Proposition \ref{prop:ef-split-reflect}(\ref{prop:ef-reflection}) 
that guarantees the existence of at least one minimiser 
with the non-strict reflection property.

\begin{lem} 
\label{lem:exists-reflect}
    Suppose \(F_i\) has \(\mathcal{R}(H)\) 
    for some \(i\) and some hyperplane \(H\).
    Let 
    \[
    	E_i' = \left( H^- \cap 
            \left( E_i \cup \Psi _H\left( E_i \right) \right) 
        \right) \cup \left( H^+ \cap 
            \left( E_i \setminus \Psi _H \left( E_i \right) \right) 
        \right)
    \]
    and set \(E' = E \setminus E_i \cup E_i'\). 
    Then \(E_i'\) satisfies \(\mathcal{R}(H)\) 
    and \(E'\) is a minimiser of \(\mathcal{F}_h(\cdot, F)\). 
\end{lem}

\begin{proof} 
    We first observe that if $x\in E_i$, 
    then $\sdist(x, F) = \sdist\left( x, F_i \right)$ 
    as a consequence of Proposition \ref{prop:small-step}. 
    Thus we may express the energy as 
    \begin{equation} 
    \label{eq:energy-split}
        \mathcal{F}_h(E, F) = 
            \sum _{i=1}^{n} \left( 
                \Per \left( E_i \right) + 
                \frac{1}{h} 
                \int _{E_i} \sdist \left( x, F_i \right) dx
            \right) + 
        	\frac{1}{\sqrt h} \left\lvert 
                \left\lvert E \right\rvert - m
            \right\rvert.
    \end{equation}

    We define the new set 
    $$E_i' = \left( 
        H^- \cap \left( E_i \cup \Psi _H\left( E_i \right) \right) 
    \right)\cup \left( 
        H^+ \cap \left( E_i \cap \Psi _H \left( E_i \right) \right)
    \right).$$
    This says to form $E_i'$ by removing the part of $E_i$ in $H^+$
    that violates $\mathcal{R}'(H)$, 
    reflecting it across $H$, and adding it back in. 
    Let us denote $S = \left( 
        E_i \setminus \Psi _H \left( E_i \right) 
    \right) \cap H^+$ so that 
    $E_i' = E_i \setminus S \cup \Psi _H(S)$. 

    Let $E' = \left( E \setminus E_i \right) \cup E_i'$. 
    When $j\neq i$ we have that 
    $E_j\cap E_i' = E_j \cap E_i = \varnothing$, 
    hence the volume of $E$ and $E'$ did not change. 

    We now argue that $\mathcal{F}_h \left( E', F \right) \leq 
        \mathcal{F}_h \left( E, F \right)$, 
    forcing equality and hence the minimality of \(E'\). 
    For this it suffices to show that 
    \begin{equation} 
    \label{eq:reduced-inequality}
        \Per \left( E_i \right) + 
            \frac{1}{h} \int _{E_i} \sdist \left( x, F_i \right) dx
        \geq \Per \left( E_i' \right) + 
            \frac{1}{h}\int _{E_i'} \sdist \left( x, F_i \right) dx.
    \end{equation}
    For the integrals, $E_i \Delta E_i' = S \cup \Psi _H (S)$, 
    so we may express 
    \begin{align*} 
        \int _{E_i} \sdist \left( x, F_i \right) dx 
        - \int _{E_i'}\sdist \left( x, F_i \right) dx 
        &= \int _{S} \sdist \left( x, F_i \right) dx - 
        \int _{\Psi _H(S)} \sdist \left( x, F_i \right) dx.
    \intertext{Performing the change of variables 
    $x\mapsto \Psi _H(x)$ in the second integral yields }
        \int _{E_i} \sdist \left( x, F_i \right) dx 
            - \int _{E_i'}\sdist \left( x, F_i \right) dx 
        &= \int _{S} \left( 
            \sdist \left( x, F_i \right) - 
            \sdist \left( x, \Psi _H \left( F_i \right)\right) 
        \right) dx. 
    \end{align*}
    Now $S\subseteq H^+$, and since $F_i$ has $\mathcal{R}(H)$, 
    it follows that $\sdist \left( x, F_i \right) \geq
    	\sdist \left( x, \Psi _H \left( F_i \right) \right)$ 
    on $H^+$ and hence on $S$. 
    Thus, 
    \begin{equation} 
    \label{eq:integral-inequality} 
        \int _{E_i} \sdist \left( x, F_i \right) dx \geq 
        \int _{E_i'}\sdist \left( x, F_i \right) dx. 
    \end{equation}

    For the perimeters, we directly show that 
    $$\mathcal{H} ^{d-1} \left( \partial E_i' \right) 
    	\leq \mathcal{H} ^{d-1} \left( \partial E_i \right).$$
    These are the perimeters of $E_i'$ and $E_i$, respectively 
    (assuming we choose an appropriate representative of these sets). 
    Combining such an inequality with \eqref{eq:integral-inequality} 
    yields \eqref{eq:reduced-inequality}. 

    To this end, 
    we observe that $\partial E_i \cap H = \partial E_i' \cap H$, 
    perhaps up to a set of $\mathcal{H} ^{d-1}$ measure zero. 
    hence we may focus on the parts of the boundary 
    not contained in $H$ itself. 
    We claim that 
    \begin{multline} 
    \label{eq:eiprime-boundary}
        \partial E_i'\setminus H \subseteq \left[ 
            H^+ \cap \partial E_i \cap 
            \Psi _H \left( \overline{E_i} \right) 
        \right] \sqcup \left[ 
        	H^+ \cap \partial \Psi _H \left( E_i \right) 
            \cap E_i ^\circ
        \right] \\ 
        \sqcup \left[ 
        	H^- \cap \partial E_i \setminus 
            \Psi _H \left( E_i^\circ \right) 
        \right] \sqcup \left[ 
        	H^- \cap \partial \Psi _H \left( E_i \right) \setminus
            \overline{E_i}
        \right]
    \end{multline}
    That the four pieces are disjoint is obvious. 

    Suppose $x\in \partial E_i'\cap H^+ = 
        \left( E_i \cap \Psi _H\left( E_i \right) \right) 
        \cap H^+\). 
    If $x\in \partial E_i$, 
    necessarily $x\in \Psi_H\left( \overline{E_i} \right)$. 
    On the other hand, if $x\notin \partial E_i$, 
    we must have $x\in E_i^\circ$. 
    Since $\partial E_i' \subseteq \partial E_i 
    \cup \partial \Psi _H \left( E_i \right)$, 
    we also get \(x\in \partial \Psi _H \left( E_i \right)\) 
    in this case.

    Now suppose $x\in \partial E_i' \cap H^- = 
        \left( E_i \cup \Psi _H \left( E_i \right) \right) \cap H^-$.
    If $x\in \partial E_i$, 
    necessarily \(x\notin \Psi _H\left( E^\circ \right)\). 
    On the other hand, if \(x\notin \partial E_i\), 
    since again \(\partial E_i' \subseteq \partial E_i \cup 
    	\partial \Psi _H \left( E_i \right)\), 
    we get for free that \(x\notin E_i^\circ \cup \partial E_i\) 
    and \(x\in \partial \Psi _H \left( E_i \right)\). 
    This concludes the proof of \eqref{eq:eiprime-boundary}. 

    We now use the disjointness to get 
    \begin{align*} 
        \Per \left( E_i' \right) 
        &\leq \mathcal{H} ^{d-1} \left( 
                \partial E_i'\cap H 
            \right) + \mathcal{H} ^{d-1} \left( 
            	H^+ \cap \partial E_i \cap 
                \Psi _H \left( \overline{E_i}\right) 
            \right) + \mathcal{H} ^{d-1} \left( 
            	H^+ \cap \partial \Psi _H \left( E_i \right)
                \cap E_i^\circ
            \right) \\ 
        & \qquad + \mathcal{H} ^{d-1} \left( 
                H^- \cap \partial E_i \setminus 
                \Psi _H \left( E_i^\circ \right) 
            \right) + \mathcal{H} ^{d-1} \left( 
            	H^- \cap \partial \Psi _H \left( E_i \right)
                \setminus \overline{E_i} 
            \right). 
    \intertext{We may erase the $'$ in the first term. 
    In the third and fifth terms, 
    we'll use the fact that $\mathcal{H} ^{d-1}$ 
    is a $\Psi _H$-invariant measure, 
    that $\Psi _H$ is a homeomorphism 
        of $\mathbb{R}^d\to \mathbb{R}^d$, 
    and that $\partial \Psi _H(A) = 
        \Psi _H \left( \partial A \right)$ 
    for any set $A\subseteq \mathbb{R}^d$. 
    Applying $\Psi _H$ to the arguments of the third and fifth terms
    therefore yields }
        \Per \left( E_i' \right) 
        &= \mathcal{H} ^{d-1} \left( \partial E_i\cap H \right) + 
            \mathcal{H} ^{d-1} \left( 
            	H^+ \cap \partial E_i \cap 
                \Psi _H \left( \overline{E_i} \right) 
            \right) + \mathcal{H} ^{d-1} \left( 
            	H^- \cap \partial  E_i 
                \cap \Psi _H \left( E_i^\circ \right)
            \right) \\ 
        & \qquad + \mathcal{H} ^{d-1} \left( 
                H^- \cap \partial E_i \setminus 
                \Psi _H \left( E_i^\circ \right) 
            \right) + \mathcal{H} ^{d-1} \left( 
            	H^+ \cap \partial E_i 
                \setminus \Psi _H \left(\overline{E_i} \right)
            \right). 
    \intertext{All five sets are disjoint by observation, 
    and they are all contained in $\partial E_i$. 
    Thus we conclude} 
        \Per \left( E_i' \right) 
    	& \leq \Per \left( E_i \right).
    \end{align*}
    Together with \eqref{eq:integral-inequality}, 
    we conclude \eqref{eq:reduced-inequality}, as desired. 
\end{proof}

When \(F_i\) actually has \(\mathcal{R}'(H)\), 
one might hope that the inequality 
\(\sdist \left( x, F_i \right) 
    \geq \sdist \left( \Psi _H(x), F_i \right)\)
becomes strict somewhere on \(S\), 
thereby making \eqref{eq:integral-inequality} strict above 
and forming a contradiction with the energy minimality of \(E\). 
However, 
it's not immediately obvious that it's impossible 
for equality to hold everywhere on \(S\). 

First, we need to characterise when the equality case 
\(\sdist \left( x, F_i \right) 
    = \sdist \left( \Psi _H(x), F_i \right)\) occurs. 
We give a ``unidirectional convexity'' property 
and provide a directional derivative 
necessary in later variational arguments. 
The proof is elementary. 

\begin{lem} 
\label{lem:equal-sdist} 
    Suppose \(U\subseteq \mathbb{R}^d\) is a bounded set, 
    \(H = H _{v, x_0}\subseteq \mathbb{R}^d\) is a hyperplane,
    and \(U\) has \(\mathcal{R}'(H)\).
    Suppose \(x\) is a point such that 
    \(\sdist \left( x, U \right) 
        = \sdist \left( \Psi _H(x), U \right) \neq 0\). 
    Then, there exists a point \(y\in \partial U\cap H\) 
    such that \(\left\lvert \sdist (x, U) \right\rvert 
        = \left\lvert x-y \right\rvert\). 

    Moreover, 
    if \(x_T := x + Tv\) satisfies 
    \(\sdist \left( x_T, U \right) 
        = \sdist \left( \Psi _H\left( x_T \right), U \right) 
        \neq 0\) for some \(T > 0\), 
    then the same is true of \(x_t := x + tv\) 
    for every \(0 < t < T\). 
    One has for such \(t\) that 
    \begin{equation} 
    \label{eq:sdist-normal-deriv}
        \frac{d}{dt} \sdist \left( x_t , U \right)
        = \frac{\left(x_t - x_0\right)\cdot v}
            {\sdist\left( x_t, U \right)}. 
    \end{equation}
    When \(\sdist \left( x_t , U\right) > 0\), 
        the above holds at \(t = T\); 
    when \(\sdist \left( x_t, U \right) < 0\), 
        the above holds at \(t = 0\).
\end{lem}

\begin{proof} 
    By replacing \(x\) with \(\Psi _H(x)\), 
    we may assume without loss of generality 
        that \(x\in H \cup H^+\).
    Suppose there exists \(y\in H^+\cap \partial U\) 
    such that \(\left\lvert \sdist (x, U) \right\rvert 
    	= \left\lvert x - y \right\rvert\). 
    Note if \(y\in H^-\) 
    then \(\left\lvert 
        \sdist\left( \Psi _H(x), U \right) 
    \right\rvert < \left\lvert x - y \right\rvert 
    	= \left\lvert \sdist(x, U) \right\rvert\), 
    contrary to our assumptions.

    Suppose \(\sdist \left( x, U \right) < 0\). 
    Since \(U\) has \(\mathcal{R}'(H)\), 
    \(\Psi _H(y)\in U^\circ\), 
    so there exists \(y' \neq \Psi _H(y)\), \(y'\in H^-\cup H\), 
    such that 
    \(\left\lvert \sdist \left( \Psi _H(x), U \right) \right\rvert
    	= \left\lvert \Psi _H(x) - y' \right\rvert\). 
    But if \(y\in H^-\), after reflecting once more, 
    \(\Psi _H(y') \notin \overline{U}\) by \(\mathcal{R}'(H)\), 
    so there must exist some \(y''\in \partial U\) 
    on the line segment between \(x\) and \(y'\). 
    \(\left\lvert x - y'' \right\rvert 
    	< \left\lvert \Psi _H(x) - y' \right\rvert 
        = \left\lvert x - y \right\rvert 
        = \left\lvert \sdist(x, U) \right\rvert\), 
    a contradiction, so we find \(y''\in H\). 
    It follows that \(\left\lvert \sdist(x, U) \right\rvert 
    	= \left\lvert x - y'' \right\rvert\). 
    When \(\sdist(x, U) > 0\), a symmetric argument applies; 
    the roles of \(H^+\) and \(H^-\) are swapped. 

    Now consider both \(x\) and \(x_T = x + Tv\). 
    If \(\sdist \left( x_T, U \right) 
        = \sdist \left( \Psi _H\left( x_T \right), U \right)\) 
    as well, 
    then by the above argument there is some 
    \(y_T \in H \cap \partial U\) such that 
    \(\left\lvert \sdist\left( x_T, U \right) \right\rvert 
    	= \left\lvert x_T - y_T \right\rvert\). 
    Let us assume without loss of generality 
    that the orthogonal projection of \(x\) onto \(H\) is \(0\). 
    We claim that \(\left\lvert y_T \right\rvert 
        = \left\lvert y \right\rvert\)

    If one has \(\left\lvert y \right\rvert < 
        \left\lvert y_T \right\rvert\), 
    then 
    \[
    	\left\lvert x_T - y \right\rvert^2 
        = \left( x_T \cdot v \right)^2 + \left\lvert y \right\rvert^2
        < \left( x_T \cdot v \right)^2 
            + \left\lvert y_T \right\rvert^2
        = \sdist \left( x_T, U \right)^2, 
    \]
    a contradiction. 
    A similar argument with \(x\) in place of \(x_T\) 
    and the roles of \(y\), \(y_T\) swapped 
    rules out the case \(\left\lvert y_T \right\rvert < 
    	\left\lvert y \right\rvert\). 
    In particular, one has 
    \(\left\lvert \sdist \left( x_T, U \right) \right\rvert 
    	= \left\lvert x_T - y \right\rvert\). 
    
    Suppose there was some \(0 < t < T\) such that, 
    with \(x_t = x + tv\), 
    one has \(\left\lvert \sdist \left( x_t, U \right) \right\rvert 
    	< \left\lvert x_t - y \right\rvert\). 
    Find \(y_t \neq y\), \(y_t \in \partial U\), such that 
    \(\left\lvert \sdist \left( x_t, U \right) \right\rvert
    	= \left\lvert x_t - y_t \right\rvert\).
    Let \(L\) be the line through \(y\) and \(y_t\), 
    and let \(w = \frac{y_t - y}{\left\lvert y_t - y \right\rvert}\).

    Let us now assume without loss of generality 
    that the orthogonal projection of \(x_t\) onto \(L\) is \(0\), 
    after another suitable translation. 
    Let \(f : \mathbb{R}^d\to \mathbb{R}\) 
        via \(z\mapsto z \cdot w\). 
    we have by assumption \(f\left( x_t \right) = 0\), 
    \(\left\lvert f(y) \right\rvert = \left\lvert y \right\rvert\), 
    and \(\left\lvert f\left( y_t \right) \right\rvert 
    	= \left\lvert y_t \right\rvert\). 
    Thus since \(\left\lvert x_t - y_t \right\rvert 
    	< \left\lvert x_t - y \right\rvert\), 
    one must have \(\left\lvert y_t \right\rvert < 
        \left\lvert y \right\rvert\). 

    Suppose \(f\left( y_t \right) < f(y)\). 
    Either \(f(x)\) or \(f\left( x_T \right)\) is nonpositive; 
    the argument proceeds identically in either case, 
    so suppose it's the former. 
    Then, we have 
    \begin{align*} 
        \left\lvert x - y_t \right\rvert^2
        &= \dist(x, L)^2 
            + \left( f(x) - f\left( y_t \right) \right)^2 \\ 
        &= \dist(x, L)^2 + f(x)^2 
            - 2 f(x) f\left( y_t \right) + f\left( y_t \right)^2. 
    \intertext{
        Using \(f\left( y_t \right) < f(y)\), 
        the sign of \(f(x)\), 
        and \(f\left( y_t \right)^2 < f(y)^2\), 
    }
        \left\lvert x - y_t \right\rvert^2
        & < \dist(x, L)^2 + \left( f(x) - f(y) \right)^2 \\ 
        &= \left\lvert x-y \right\rvert^2 \\ 
        &= \sdist \left( x, U \right)^2,
    \end{align*}
    a contradiction. 
    When \(f\left( y_t \right) > f(y)\), 
    a symmetric argument applies. 
    We conclude \(f \left( y_t \right) = f(y)\), 
    but \(f\) is injective on \(L\) 
    and this contradicts \(y_t \neq y\).
    It follows that 
    \(\left\lvert\sdist \left( x_t, U \right)\right\rvert
    	= \left\lvert x_t - y \right\rvert\)
    for all \(0 \leq t \leq T\); 
    the derivative \eqref{eq:sdist-normal-deriv} 
    at interior points \(0 < t < T\) follows 
        from elementary calculus. 

    It remains to verify the derivatives at the endpoints. 
    We suppose \(\sdist \left( x_t, U \right) > 0\); 
    the argument for the other sign is symmetric. 
    Let \(T_j\) be a sequence decreasing to \(T\), 
        and denote \(x_j = x + T_j v\). 
    Let \(y_j\in \partial U\) 
    such that \(\sdist \left( x _j, U \right)
    	= \left\lvert x_j - y_j \right\rvert\) for all \(j\). 
    Let \(y_\infty\) be any limit point of \(\left( y_j \right)\); 
    along an unlabelled subsequence \(y_j\to y_\infty\), 
    and by continuity we have 
    \(\sdist \left( x_T, U \right) 
        = \left\lvert x_T - y_\infty \right\rvert\).
    Following the arguments at the beginning of this proof, 
    we necessarily have \(y_\infty \in H\), 
    so in particular \(\left(y_j - x_0\right)\cdot v \to 0\). 

    Since \(\left\lvert x_T - y_\infty \right\rvert 
        = \sdist \left( x_T, U \right) 
        \leq \left\lvert x_T - y_j \right\rvert\) 
    and \(\left\lvert x_j - y_j \right\rvert 
    	= \sdist \left( x_j, U \right) 
        \leq \left\lvert x_j - y_\infty \right\rvert\),
    squaring everything and subtracting yields 
    \[
        \left\lvert x_j - y_j \right\rvert^2 
            - \left\lvert x_T - y_j \right\rvert^2 
        \leq \sdist \left( x_j, U \right)^2 
            - \sdist \left( x_T, U \right)^2 
        \leq \left\lvert x_j - y_\infty \right\rvert^2 
        	- \left\lvert x_T - y_\infty \right\rvert^2. 
    \]
    Expanding everything in terms of \(T_j\) and \(T\), 
    one finds 
    \[
        T_j^2 - T^2 - 2 \left( T_j - T \right) 
            \left( y_j - x_0\right) \cdot v 
        \leq \sdist \left( x_j, U \right)^2 
            - \sdist \left( x_T, U \right)^2 
        \leq T_j^2 - T^2 - 2 \left( T_j - T \right) 
            \left( y_\infty - x_0 \right) \cdot v. 
    \]
    Dividing by \(T_j - T\) thus yields 
    \[
    	T_j + T - 2 \left( y_j - x_0 \right) \cdot v 
        \leq \frac{\sdist \left( x_j, U \right)^2 
            - \sdist \left( x_T, U \right)^2}{T_j - T} 
        \leq T_j + T - 2 \left( y_\infty - x_0 \right) \cdot v. 
    \]
    But \(y_j \cdot v \to y_\infty \cdot v = x_0 \cdot v\)
        since \(y_\infty \in H _{v, x_0}\). 
    On the other hand, \(T = \left( x_T - x_0\right) \cdot v\). 
    Thus both sides tend to \(2\left( x_T - x_0 \right)\cdot v\); 
    this is independent of our limit point \(y_\infty\) 
    and of the sequence of times \(T_j\). 
    We conclude the derivative \eqref{eq:sdist-normal-deriv} 
    at \(t = T\). 
\end{proof} 

We may now strengthen Lemma \ref{lem:exists-reflect} 
in the case that \(F_i\) has \(\mathcal{R}'(H)\): 

\begin{lem} 
\label{lem:every-reflect} 
    Suppose \(F_i\) has \(\mathcal{R}'(H)\) 
    for some \(i\) and some hyperplane \(H\).
    Then \(E_i\) has \(\mathcal{R}(H)\). 
\end{lem}

\begin{proof} 
    We may assume without loss of generality 
        that \(H = H _{e_1, 0}\) 
    after a suitable rotation and translation. 
    Recall the auxiliary set \(S = E_i \cap H^+ \setminus 
    	\left( \Psi _H\left( E_i \right) \cap H^- \right)\); 
    we will show \(\left\lvert S \right\rvert = 0\) 
    so that \(E_i\) has \(\mathcal{R}(H)\). 

    By minimality of \(E_i\), 
    we had \(\sdist\left( x, F_i \right) = 
    	\sdist \left( \Psi _H(x), F_i \right)\) on \(S\). 
    Since \(\sdist \left( x, F_i \right) 
    	> \sdist \left( \Psi _H(x), F_i \right)\) 
    on an open neighbourhood of \(\partial F_i\cap H^+\) 
    by virtue of \(\mathcal{R}'(H)\), 
    \(\sdist \left( x, F_i \right) \neq 0\) anywhere on \(S\). 

    Replace \(S\) with any connected component of \(S\); 
    we may assume \(\sdist\left( x, F_i \right)\) 
        has a constant sign on \(S\). 
    We will define \(E_i' = E_i \setminus S \cup \Psi _H(S)\) 
        and \(E' = E\setminus E_i \cup E_i'\), 
    though \(E_i'\) need not have \(\mathcal{R}(H)\). 

    Let \(\Phi (x)\) be a smooth compactly supported vector field 
    such that \(\Phi (x) \equiv e_1\) 
        on an open neighbourhood of \(\overline{E_i\cup E_i'}\) 
    and so that \(\Phi (x)\equiv 0\) 
        near \(E_j\) for all \(j \neq i\). 
    Applying Proposition \ref{prop:el-discrete} 
        to both \(E\) and \(E'\), 
    noting that \(\Div _T(\Phi ) = 0\) 
    everywhere on \(\partial E_i\) and \(\partial E_i'\), 
    we get 
    \begin{align*} 
        \int _{\partial E_i}\frac{1}{h}\sdist \left( x, F_i \right) 
            e_1 \cdot \nu _{\partial E_i}(x) d \mathcal{H} ^{d-1}(x)
        = \lambda \int _{\partial E_i} 
            e_1\cdot \nu _{\partial E_i}(x) d\mathcal{H} ^{d-1}(x) 
        = 0,
    \end{align*}
    where we applied the divergence theorem for the last equality. 
    The same equation holds with \(E_i'\) in place of \(E_i\); 
    subtracting the two 
    and then applying the divergence theorem yields 
    \begin{equation}
    \label{eq:s-variation}
        \int_S \frac{\partial}{\partial x_1} 
            \sdist\left( x, F_i \right) dx - 
        \int _{\Psi _H(S)} \frac{\partial}{\partial x_1} 
        	\sdist \left( x, F_i \right) dx 
        = 2\int_S \frac{\partial}{\partial x_1} 
        	\sdist \left( x, F_i \right) dx 
        = 0. 
    \end{equation}
    The first equality is from the change of variables 
    \(x\mapsto \Psi _H(x)\) on the second integral. 

    But by Lemma \ref{lem:equal-sdist}, 
    upon differentiating under the integral 
        \eqref{eq:s-variation} becomes 
    \[
    	\int_S \frac{x \cdot e_1}{\sdist \left( x, F_i \right)} 
        	dx = 0.
    \]
    Since \(S\subseteq H^+\), \(x\cdot e_1 > 0\) always, 
    and \(\sdist \left( x, F_i \right)\neq 0\) 
        has a constant sign on \(S\) by assumption. 
    Thus this can only occur if \(\left\lvert S \right\rvert = 0\). 
\end{proof}

We will now study sets \(E = E_1\sqcup\cdots\sqcup E_n\)
for which \(E_i\) has \(\mathcal{R}(H)\) but not \(\mathcal{R}'(H)\), 
then show that none of these 
    can be minimisers of \(\mathcal{F}_h(\cdot, F)\).

When this happens, 
there must be some \(x\in H^+ \cap \partial E_i\) 
so that \(\Psi _H(x) \in \partial E_i\). 

Let \(B^+\) be the connected component of \(\partial E_i\cap H^+\) 
    containing \(x\); 
likewise, 
let \(B^-\) be the connected component of \(\partial E_i\cap H^-\) 
    containing \(\Psi _H(x)\). 
Noting that \(\sdist\left( x, \Psi _H\left( F_i \right) \right) 
	\geq \sdist\left( x, F_i \right)\) for \(x\in H^-\) 
since \(F_i\) has \(\mathcal{R}'(H)\), 
we have from the pointwise Euler-Lagrange equation 
    \eqref{eq:pointwise-discrete-el} 
(justifying its use when \(2 \leq d \leq 7\) 
	via Proposition \ref{prop:minimiser-regular}) 
that any local paremeterisation of \(B^-\) 
and \(\Psi _H\left( B^+ \right)\) as graphs must satisfy 
\(H _{B^-} \geq H _{\Psi _H \left( B^+ \right)}\) pointwise. 
But using the contact point \(\Psi _H(x)\), 
the ordering of these (local) graphs 
    by \(E_i\) having \(\mathcal{R}(H)\), 
and the strong maximum principle, 
we may actually conclude that \(B^- = \Psi _H\left( B^+ \right)\). 
Moreover, 
the Euler-Lagrange equation implies 
that \(\sdist \left( x, F_i \right) = 
	\sdist \left( \Psi _H(x), F_i \right)\) 
everywhere along \(B^+\) and \(B^-\). 

We will then consider two main cases: 
\begin{enumerate}[label=(C\arabic*)] 
    \item \label{case:floating} 
    \(\overline{B^+}\subseteq H^+\) and 

    \item \label{case:grounded} 
    \( \overline{B^+}\cap H \neq \varnothing\). 
\end{enumerate}
These are exhaustive, 
and we will prove Proposition \ref{prop:ef-split-reflect} 
in each case separately. 

\begin{proof}
[Proof of Proposition \ref{prop:ef-split-reflect}] 
    Let \(E = E_1\sqcup\cdots\sqcup E_n\) 
    be a minimiser of \(\mathcal{F}_h(\cdot, F)\). 
    Recall we assume \(F_i\) has \(\mathcal{R}'(H)\) 
        for some hyperplane \(H = H _{v, x_0}\); 
    we will assume without loss of generality \(H = H _{e_1, 0}\).
    By Lemma \ref{lem:every-reflect}, 
    \(E_i\) has \(\mathcal{R}(H)\). 
    Following the preceeding discussion, 
        we will show by way of contradiction 
        that \(E_i\) must have \(\mathcal{R}'(H)\). 
    So suppose in fact \(E_i\) does not have \(\mathcal{R}'(H)\). 

    We first consider \ref{case:floating}. 
    Let \(U\) be the open set bounded by \(B^+\). 
    For any \(x\in U\), 
    there are points \(x_- := x + t_- v\), \(x_+ := x + t_+v\), 
    both belonging to \(B^+\), for some real numbers \(t _{\pm}\). 
    We had shown that \(\sdist \left( x _{\pm}, F_i \right) 
    = \sdist \left( \Psi _H \left( x _{\pm} \right), F_i \right)\), 
    hence by the ``unidirectional convexity'' 
    in Lemma \ref{lem:equal-sdist}, 
    \(\sdist \left( x, F_i \right) 
    	= \sdist \left( \Psi _H(x), F_i \right)\) as well. 
    Note that the directional derivative 
    \[
    	\frac{\partial}{\partial x_1} \sdist \left( x, F_i \right)
        	= \frac{x \cdot e_1}{\sdist \left( x, F_i \right)}
    \]
    therefore holds everywhere on \(U\). 

    In addition, since \(F_i\) has \(\mathcal{R}'(H)\), 
    there exists no \(x\in U\) 
    such that \(\sdist \left( x, F_i \right) = 0 \).
    Therefore \(\sgn \sdist \left( x, F_i \right)\) 
        is constant on \(U\) by continuity and connectedness. 

    Let \(\Phi \) be a smooth compactly supported vector field
    equal to \(e_1\) on an open neighbourhood of \(B^+\) 
    and \(0\) on every other connected component of \(\partial E\).
    Apply the Euler-Lagrange equation \eqref{eq:el-discrete}, 
    noting that \(\Div_T \Phi = 0\) everywhere on \(\partial E\): 
    \[
    	\frac{1}{h}\int _{B^+} 
            \sdist \left( x, \partial F_i \right) 
            e_1 \cdot \nu _{B^+}(x)\ d \mathcal{H} ^{d-1}(x)
        = \lambda \int _{B^+} 
            e_1 \cdot \nu _{B^+}(x)\ d \mathcal{H} ^{d-1}(x).
    \]
    By the divergence theorem, the right-hand-side is zero 
    whilst the left-hand-side is 
    \[
        \frac{1}{h}\int _U 
            \frac{\partial}{\partial x_1} 
            \sdist \left( x, F_i \right) dx 
        = \frac{1}{h}\int_U 
            \frac{e_1 \cdot x}{\sdist \left( x, F_i \right)} dx 
        = 0. 
    \]
    But this is impossible: 
    \(U\subseteq H^+\) is nonempty and open,
    and the integrand has a strict sign.
    
    Now consider \ref{case:grounded}.
    There is a single connected component \(B\) of \(\partial E_i\)
    containing both \(B^+\) and \(B^-\), 
    and \(\Psi _H(B) = B\). 
    Let \(U\) be the open set bounded by \(B\). 
    By the same argument as in the preceeding case, 
    \(\sgn \sdist \left( x, F_i \right)\) is constant on \(U\), 
    and the directional derivative \eqref{eq:sdist-normal-deriv} 
    holds on \(U\) too. 
    Moreover, 
    since \(\sdist \left( x, F_i \right)\) is never zero on \(U\), 
    either \(U\subseteq F_i^\circ\) 
    or \(U \cap \overline{F_i} = \varnothing\). 

    We will consider two subcases now: 
    \begin{enumerate}[label=(SC\arabic*)] 
    \item \label{subcase:opposite-side} 
        Either \(U\cap \overline{F_i} = \varnothing\) 
        while \(E_i\) intersects \(U\) 
        on every open neighbourhood of \(B\), 
        or \(U\subseteq F_i^\circ\) 
        yet \(E_i\) does not intersect \(U\) 
        on sufficiently small open neighbourhoods of \(B\).
        In words, \(E_i\) and \(F_i\) 
        ``occupy opposite sides of \(B\)''. 

    \item \label{subcase:same-side} 
        The complement of the above case: 
        \(E_i\) and \(F_i\) ``occupy the same side of \(B\)''. 
    \end{enumerate}
    
    In the first subcase \ref{subcase:opposite-side}, 
    the two situations are symmetric, 
    and we will assume \(U \cap \overline{F_i} = \varnothing\)
    while \(E_i\) intersects \(U\) 
    on all open neighbourhoods of \(B\). 
    In this case, it makes sense to ``delete'' \(U\) from \(E_i\),
    and we demonstrate that the soft mass penalty 
    is outweighed by the other decreases in energy. 
    Specifically, we construct the competitor 
    \(E' = E \setminus U'\), where \(U' = U \cap E_i\).
    Since \(U\) is bounded by a connected component 
        of \(\partial E_i\), 
    this reduces the perimeter of \(E'\) by \(\Per (U')\). 
    Thus, 
    \begin{equation} 
    \label{eq:delete-energy}
        \mathcal{F}_h (E', F) 
        \leq \mathcal{F}_h(E, F) - \Per (U')
        	- \frac{1}{h}\int _{U'}
                \dist \left( x, \partial F_i \right) dx 
            + \frac{1}{\sqrt h} \left\lvert U' \right\rvert.
    \end{equation}
    Let \(\pi \) denote the orthogonal projection onto \(H\). 
    For \(x\in H\), denote by \(U'_x = \pi ^{-1}(x) \cap U'\). 
    We have by Tonelli's theorem that 
    \begin{align*} 
        \int _{U'} \dist \left( x, \partial F_i \right) dx 
        &= \int _{\pi (U')} \int _{U'_x} 
            \dist\left( y, \partial F_i \right) 
        	d \mathcal{H}^1(y)\ d \mathcal{H} ^{d-1}(x). 
    \intertext{
    Recalling that \(\sdist \left( x, F_i \right)
    	= \sdist \left( \Psi _H(x), F_i \right)\) on \(U'\), 
    we deduce by Lemma \ref{lem:equal-sdist} 
    \(\dist\left( y, \partial F_i \right) \geq \dist(y, H)\) 
    for all \(y\in U'\). 
    Hence, }
        \int _{U'} \dist \left( x, \partial F_i \right) dx 
    	& \geq \int _{\pi (U')} \int _{U'_x} 
        	\dist \left( y, H \right)
            d \mathcal{H}^1(y)\ d \mathcal{H} ^{d-1}(x). 
    \intertext{
    This inner integral is maximised 
    among sets with equal \(\mathcal{H} ^1\)-measure precisely when 
    \(U'_x = \left\lbrace x + te_1 : 
    	\left\lvert t \right\rvert < 
        \frac{1}{2} \mathcal{H}^1\left( U'_x \right) 
    \right\rbrace\). 
    Integrating this yields }
        \int _{U'} \dist \left( x, \partial F_i \right) dx 
        &= \int _{\pi (U')} 
        	\frac{1}{4} \mathcal{H}^1\left( U_x' \right)^2
            d \mathcal{H} ^{d-1}(x).
    \end{align*}

    We therefore find that 
    \begin{align*} 
        -\frac{1}{h}\int _{U'} 
        	\dist \left( x, \partial F_i \right) dx 
        + \frac{1}{\sqrt h}\left\lvert U' \right\rvert 
        & \leq \int _{\pi (U')} \left( 
            \frac{\mathcal{H}^1\left( U_x' \right)}{\sqrt h} 
        	- \frac{\mathcal{H}^1\left( U_x' \right)^2}{4h} 
        \right) d \mathcal{H} ^{d-1}(x) \\
        &= \int _{\pi (U')} \left( 1 - \left( 
            \frac{\mathcal{H}^1\left( U_x' \right)}{2\sqrt h} - 1 
        \right) \right) d \mathcal{H} ^{d-1}(x) \\ 
        & < \int _{\pi (U')} 1\ d \mathcal{H} ^{d-1}(x). 
    \intertext{
    Observe that \(\pi\) maps \(\partial U'\) onto \(\pi (U')\). 
    Hence a change of coordinates yields }
        -\frac{1}{h}\int _{U'} 
        	\dist \left( x, \partial F_i \right) dx 
        + \frac{1}{\sqrt h}\left\lvert U' \right\rvert
        & < \int _{\partial U'} 
        	\left\lvert \nu _{\partial U'}(x) \cdot e_1 \right\rvert 
            d \mathcal{H} ^{d-1}(x) \\ 
        & \leq \Per(U'). 
    \end{align*}
    Inserting this into \eqref{eq:delete-energy} yields 
    \[
    	\mathcal{F}_h(E', F) < 
            \mathcal{F}_h(E, F) - \Per(U') + \Per(U'), 
    \]
    contradicting the energy minimality of \(E\). 
    We thus rule out \ref{subcase:opposite-side}. 
    Note that in the symmetric sub-subcase, 
        one sets \(E' = E \cup U\) instead. 

    Finally, consider \ref{subcase:same-side}. 
    Let \(\Phi \) be a compactly supported smooth vector field 
    such that \(\Phi \equiv e_1\) on \(B\) 
    and \(\Phi \equiv 0\) on \(\partial E \setminus B\). 
    Let us define the auxiliary function 
    \[
        f(t) = \mathcal{F}_h \left( 
            \left( \Id + t \Phi  \right)_\# E, F
        \right).
    \]
    A first variation yields (cf. \eqref{eq:el-discrete}) 
    \[
        f'(0) = \int _{\partial B} \left( 
        	\Div_T \Phi + 
            \frac{1}{h}\sdist \left( x, F \right) 
                \Phi \cdot \nu _{\partial E}(x) - 
            \lambda \Phi \cdot \nu _{\partial E}(x) 
        \right) d \mathcal{H} ^{d-1}(x). 
    \]  
    \(\Div_T \Phi \equiv 0\) everywhere on \(\partial E\). 
    By symmetry of \(B\), 
    on which \(\Phi \cdot \nu _{\partial E}(x) 
        = e_1 \cdot \nu _{\partial E}(x)\), 
    the term involving \(\lambda \) vanishes. 
    Thus this simplifies to 
    \[
    	f'(0) = \frac{1}{h}\int _{\partial B} 
        	\sdist \left( x, F \right) 
            e_1 \cdot \nu _{\partial E}(x) 
            d \mathcal{H} ^{d-1}(x) = 0. 
    \]
    Appealing to the last part of Lemma \ref{lem:equal-sdist}, 
    we may take a one-sided second derivative. 
    Approaching \(0\) from above 
    when \(\sdist \left( x, F \right) > 0\) on \(B\) 
    and approaching \(0\) from below 
    when \(\sdist \left( x, F \right) < 0\),  
    we may then put the one-sided derivative under the integral: 
    \begin{align*} 
    	\lim _{t\to 0 ^{\pm}} \frac{f'(t)}{t} 
        &= \int_B \frac{x \cdot e_1}{\sdist(x, F)} 
        	e_1\cdot \nu _{\partial E}(x) 
            d \mathcal{H} ^{d-1}(x). 
    \intertext{Now use the divergence theorem: 
    if \(U\) is the open set bounded by \(B\), 
    we may again appeal to the 
    ``unidirectional convexity'' and directional derivative 
    of Lemma \ref{lem:equal-sdist}: }
    	\lim _{t\to 0 ^{\pm}} \frac{f'(t)}{t} 
        &= -\int_U \frac{
            \sdist(x, F)^2 - \left( x\cdot e_1 \right)^2
        }{\left\lvert \sdist(x, F) \right\rvert^3} dx. 
    \intertext{Note the sign: 
    \(\nu _{\partial E}(x) = - \nu _{\partial B}(x)\) 
    precisely when \(\sdist \left( x, F \right) > 0\) on \(B\). 
    But \(\sdist(x, F)^2 \geq \left( x \cdot e_1 \right)^2\) 
    on \(U\), 
    with a strict inequality near \(U\cap H\) 
    by Lemma \ref{lem:equal-sdist}, hence }
    	\lim _{t\to 0 ^{\pm}} \frac{f'(t)}{t} 
        & > 0. 
    \end{align*}
    But this positive second derivative implies 
        (e.g. by Taylor's theorem) 
    that \(f(t) < f(0)\) for \(t\) sufficiently small, 
    contradicting the energy minimality of \(E\). 
    
    We conclude that neither cases 
    \ref{case:floating} or \ref{case:grounded} are possible, 
    hence \(E_i\) must have \(\mathcal{R}'(H)\). 
\end{proof}

\section{Proofs of the Qualitative Results}
\label{sec:mainproofs} 

In this section we prove Theorem \ref{theorem:separation}, 
Theorem \ref{theorem:one-stable}, 
and Proposition \ref{prop:preserved-order}
by passing the results for approximate flat flows 
to their pointwise-in-time \(L^1\) limits. 
Since the perimeters of \(\Omega ^{h}(t)\) are uniformly bounded
in both \(t\) and in \(h\), 
any sequential limit at a fixed time \(t\) 
will be a set of finite perimeter. 
We keep the convention of choosing a good representative 
for sets of finite perimeter in Section \ref{sec:preliminary}. 

In the following proofs, 
we let \(\Omega (0) = 
    \Omega _1(0) \sqcup \cdots \sqcup \Omega _n(0)\) 
as in the assumptions of Theorem \ref{theorem:separation}: 
we have \(x_i \in \mathbb{R}^d\) and \(r_i, R_i > 0\), 
where \(R_i = \omega _d ^{-1/d }
    \left\lvert \Omega (0) \right\rvert ^{1/d} + 4r_i\) 
for each \(i\), 
\(\Omega _i(0) \subseteq B _{r_i}\left( x_i \right)\), 
and \(\overline{B} _{R_i} \left( x_i \right)\) 
are pairwise disjoint.
Let \(\Omega (t)\) be a flat flow solution of \eqref{eq:vpmcf} 
starting from \(\Omega (0)\), 
expressed as a limit \(\lim _{k\to\infty} \Omega ^{h_k}(t)\)
of approximate flat flows for some time steps \(h_k \downarrow 0\). 

We first prove Theorem \ref{theorem:separation}, 
a straightforward consequence of Theorem \ref{theorem:discrete-order}.

\begin{proof}[Proof of Theorem \ref{theorem:separation}] 
    By Theorem \ref{theorem:discrete-order}, 
    \(\Omega ^{h_k}(t) = 
    	\Omega ^{h_k}_1(t) \sqcup \cdots \sqcup \Omega ^{h_k}_n(t)\)
    for all \(t > 0\), 
    where \(\Omega ^{h_k}_i(t) = 
        \Omega ^{h_k}(t) \cap B _{R_i}\left( x_i \right)\). 
    We abbreviate \(\mathcal{B} = 
        \bigcup _{i=1}^{n} B _{R_i}\left( x_i \right)\). 

    Suppose \(x\notin \mathcal{B}\). 
    Then by Theorem \ref{theorem:discrete-order}, 
    one has \(\left\lvert 
        \Omega ^{h_k}_i(t) \cap B _{r_i}\left( x \right) 
    \right\rvert = 0\) 
    for any \(i = 1,\ldots, n\), 
    for all \(k\) sufficiently large, 
    and for all \(t > 0\); 
    passing to the limit and taking the summing over \(i\) 
    we have \(\left\lvert \Omega (t) \cap B_r(x)\right\rvert = 0 \)
    for \(r = \min r_i > 0\), 
    hence (recalling our convention for sets of finite perimeter) 
    \(x\notin \Omega \). 
    Setting \(\Omega _i(t) = \Omega (t) \cap B _{R_i}(t)\), 
    we conclude Theorem \ref{theorem:separation}. 
\end{proof}

The proof of Proposition \ref{prop:preserved-order} 
also follows readily from Theorem \ref{theorem:discrete-order};
one essentially only needs to show 
the lower-semicontinuity of the ``distance between boundaries'' 
with respect to \(L^1\). 
We continue with the same notation and assumptions as above. 

\begin{proof}[Proof of Proposition \ref{prop:preserved-order}] 
    Suppose \(Q\) witnesses \(\Omega _i(0) \prec \Omega _j(0)\) 
    for some \(i, j\). 
    By Theorem \ref{theorem:discrete-order}, 
    \(Q\) witnesses \(\Omega ^{h_k}_i(t) \prec \Omega ^{h_k}_j(t)\)
    for all \(t \geq 0\). 
    Suppose \(x\notin \overline{\Omega_j(t)}\) for some \(t > 0\).
    Then for some \(r > 0\) sufficiently small, 
    \(\left\lvert B_r(x) \cap \overline{\Omega_j(t)} \right\rvert 
        = 0\), 
    hence by the pointwise \(L^1\) convergence, 
    the \(L^1\)-continuity of \(Q\), 
    and the containment \(Q \left( \Omega ^{h_k}_i(t) \right) 
    	\ssubset \Omega ^{h_k}_j(t)\) 
    one must have 
    \[
        \left\lvert 
            B_r(x) \cap Q \left( \Omega_i(t) \right) 
        \right\rvert 
        \leq \lim _{k\to\infty} \left\lvert 
        	B_r(x) \cap \Omega ^{h_k}_j(t) 
        \right\rvert = 0.
    \]  
    Thus \(Q \left( \Omega _i(t)\right) \subseteq 
        \overline{\Omega _j(t)} \).

    Consider now \(x\in Q\left(\partial \Omega _i(t)\right)\) 
    and \(y\in \partial \Omega _j(t)\), 
    chosen so that 
    \begin{equation} 
    \label{eq:dist-exact} 
        \left\lvert x-y \right\rvert = 
        \dist \left( 
        	Q \left( \partial \Omega _i(t) \right), 
            \partial \Omega _j(t)
         \right). 
    \end{equation}
    For arbitrary \(r > 0\), 
    we have by convention that 
    \[
        0 < \left\lvert 
            B_r(x) \cap Q \left(\Omega _i(t)\right) 
        \right\rvert, \left\lvert 
            B_r(y) \cap \Omega _j(t) 
        \right\rvert < \left\lvert B_r(x) \right\rvert. 
    \]
    Thus for \(k\) sufficiently large, 
    both \(B_r(x) \cap Q \left( \Omega ^{h_k}_i(t) \right)\)
    and \(B_r(y) \cap \Omega ^{h_k}_j(t)\)
    have masses strictly between \(0\) 
    and \(\left\lvert B_r(x) \right\rvert\), 
    hence by convention 
    both \(B_r(x) \cap Q \left( \partial \Omega ^{h_k}_i(t) \right)\)
    and \(B_r(y) \cap \partial \Omega ^{h_k}_j(t)\)
    are nonempty. 

    It follows from Theorem \ref{theorem:discrete-order} 
    and the triangle inequality that 
    \[
        \dist \left( 
        	Q \left( \partial \Omega_i(0) \right), 
            \partial \Omega _j(0) 
        \right) \leq 
    	\limsup _{k\to\infty} \dist \left( 
        	Q \left( \partial \Omega ^{h_k}_i(t) \right), 
            \partial \Omega ^{h_k}_j(t)
        \right) \leq \left\lvert x - y \right\rvert + 2r; 
    \]
    applying \eqref{eq:dist-exact}, 
    then sending \(r\to 0\) recovers 
    \[
        \dist \left( 
        	Q \left( \partial \Omega_i(0) \right), 
            \partial \Omega _j(0) 
        \right) \geq 
        \dist \left( 
        	Q \left( \partial \Omega_i(t) \right), 
            \partial \Omega _j(t) 
        \right) 
    \]
    for all \(t > 0\). 
\end{proof}   

The proof of Theorem \ref{theorem:one-stable-a} 
hinges upon the stability of our reflection properties 
under \(L^1\) limits. 
We will use the Lipschitz stability 
at the level of approximate flat flows 
to deduce some large set of reflection properties 
preserved by these flows, 
then pass these reflection properties through the limit
and convert them back into a statement of Lipschitz stability
for the \emph{bona fide} flat flows. 
We begin with a preparatory lemma: 

\begin{lem}
\label{lem:reflection-l1-stable}
    Let \(A_k, A\subseteq\mathbb R^d\) 
    be sets of finite perimeter with \(A_k\to A\) in \(L^1\). 
    Let \(H\) be any hyperplane. 
    If \(A_k\) has \(\mathcal{R}(H)\) for all \(k\), 
    then so does \(A\). 
\end{lem}

\begin{proof} 
    Suppose \(x\in H^- \setminus \overline{A}\). 
    Then for some \(r > 0\) one has \(B_r(x) \subseteq H^-\) and 
    \(\left\lvert B_r(x) \cap \overline{A} \right\rvert = 0\). 
    By \(L^1\) convergence and the containment 
    \(\Psi_H\left( H^+ \cap A_k \right) 
        \subseteq H^- \cap \overline{A_k} \), 
    one gets 
    \[
        \lim _{k\to\infty} \left\lvert 
            \Psi _H \left( H^+\cap A_k \right) \cap B_r(x) 
        \right\rvert \leq 
        \lim _{k\to\infty} \left\lvert 
        	\overline{A_k}\cap B_r(x) 
        \right\rvert = 
        \left\lvert \overline{A} \cap B_r(x) \right\rvert = 0,
    \]
    hence \(\Psi _H \left( H^+ \cap A \right) \cap B_r(x)\) 
    has measure zero. 
    By convention, in fact it is empty; 
    it thus follows that \(\Psi _H \left( H^+ \cap A \right) 
        \subseteq \overline{A} \cap H^-\), 
    i.e. \(A\) has \(\mathcal{R}(H)\). 
\end{proof}

We again keep the same assumptions and notation 
from the preceeding proofs. 

\begin{proof}[Proof of 
    Theorem \ref{theorem:one-stable}\ref{theorem:one-stable-a}.] 
    
    Let \(\Omega (t)\) be a flat flow solution 
    starting from \(\Omega (0)\). 
    Let \(h_k\downarrow 0\) be a sequence of time steps 
    such that \(\Omega (t)\) is the pointwise-in-time 
    \(L^1\) limit of \(\Omega ^{h_k}(t)\). 

    Set \(\epsilon = \left\lVert f_0 \right\rVert 
        _{C ^{0, 1}\left( 
            \partial B _{R}\left( x_0 \right) 
        \right)}\).
    Setting \(r_0 = \max \left( 1, \frac{R}{C_2} \right) \epsilon \),
    we have by Theorem \ref{theorem:reflection-iff-lipschitz} 
    that \(\Omega _1(0)\) has \(\mathcal{R}'\left[ 
    	B _{r_0}\left( x_0 \right) \right]\). 
    Our argument in the proof of Corollary \ref{cor:discrete-biggest}
    essentially passes through to the limit. 
    We find for each \(k\) sufficiently large 
    and any \(t \geq 0\) 
    that \(\Omega ^{h_k}_1(t)\) has \(\mathcal{R}'\left[ 
    	B _{r_0}\left( x_0 \right) \right]\) 
    (see \eqref{eq:biggest-reflection}). 

    By Lemma \ref{lem:reflection-l1-stable}, 
    \(\Omega _1(t)\) therefore has \(\mathcal{R} \left[ 
    	B _{r_0}\left( x_0 \right) \right]\) for all \(t \geq 0\). 
    For all \(k\) sufficiently large, 
    we also have the mass bound 
    \(\left\lvert \Omega ^{h_k}_1(t) \right\rvert \geq \frac{m}{2n}\),
    thus taking limits \(\left\lvert \Omega _1(t) \right\rvert
    	\geq \frac{m}{2n}\) for all \(t \geq 0\) as well. 
    Setting 
    \[
    	R_M = \left( \frac{m}{2n \omega _d} \right) ^{\frac{1}{d}},
    \]
    by the lower bound on mass we must have 
    \[
    	\sup _{x\in \Omega _1(t)} \left\lvert x-x_0 \right\rvert
        	\geq R_M. 
    \]
    Therefore, assuming \(\epsilon _0\) was small enough 
    so that \(4r_0 < \max \left( 1, \frac{R}{C_2} \right) \epsilon_0 
        < R_M\), 
    we may apply Proposition \ref{prop:area-bound} 
    in conjunction with Theorem \ref{theorem:reflection-iff-lipschitz}
    to conclude that \(\partial \Omega _1(0)\) 
    is the graph of some Lipschitz function \(f_t\) 
    over some ball \(\partial B _{R(t)} \left( x_0 \right)\) 
    such that 
    \[
    	\left\lVert f_t \right\rVert _{C ^{0,1 }\left(
            \partial B _{R(t)} \left( x_0 \right) \right)}
        \leq \frac{C_1}{R} 
            \max \left( 1, \frac{R}{C_2} \right) \epsilon. 
    \]
\end{proof}

To prove the second part of Theorem \ref{theorem:one-stable}, 
we need to import a long-time convergence theorem. 

\begin{theorem}[{\cite[Theorem 1.1]{julin2020}}]
\label{theorem:julin}
    Let \(d\in\{2,3\}\), 
    and let \(\Omega(t)\) be a flat flow 
    from a bounded set of finite perimeter with mass \(m>0\).

    There are \(N\in\mathbb N\) disjoint balls 
    of equal radii \(r>0\) and centres \(c_1(t),\ldots,c_N(t)\) 
    so that the union 
    \(F(t) = \bigcup _{i=1}^{N} B_r \left( c_i(t) \right)\)
    has mass \(m\) and satisfies 
    \[
        \lim _{t\to\infty} \sup _{x\in \partial \Omega (t)} 
        	\dist \left( x, \partial F(t) \right) = 0.
    \]  
\end{theorem}

\begin{proof}[Proof of 
Theorem \ref{theorem:one-stable}\ref{theorem:one-stable-b}.] 
    Let \(N, r, c_i(t)\) be as in Theorem \ref{theorem:julin}. 
    Since \(c_i(t) \in 
        \bigcup _{j=1}^{n} B _{R_j} \left( x_j \right)\) 
    by Theorem \ref{theorem:separation}, 
    along a sequence of times \(t_j\to\infty\) we have 
    that \(c_i \left( t_j \right) \to c_i \in \mathbb{R}^d\). 
    Let \(F_\infty = \bigcup _{i=1}^{N} 
        B_r \left( c_i(\infty) \right)\); 
    clearly 
    \begin{equation} 
    \label{eq:lim-dist-tj}
        \lim _{j\to\infty} 
        \sup _{x\in \partial \Omega \left( t_j \right)}
        \dist \left( x, \partial F_\infty \right) 
            = 0.
    \end{equation}

    By Theorem \ref{theorem:one-stable}\ref{theorem:one-stable-a}, 
    we may assume without loss of generality that 
    \begin{equation} 
    \label{eq:lim-dist-omega1} 
    	\lim _{j\to\infty} 
        \sup _{x\in \partial \Omega _1\left( t_j \right)}
        \dist \left( x, \partial B_r\left( c_1 \right) \right) 
            = 0.
    \end{equation} 
    \(\partial \Omega _1(t)\) remains a small graph over a sphere, 
    so the above statement is false when \(B_r \left( c_1 \right)\)
    is replaced by a union of two or more 
    of the \(B_r \left( c_i \right)\)'s. 
    However, if \eqref{eq:lim-dist-omega1} is false 
    for any of the \(B_r \left( c_i \right)\)'s, 
    this would contradict \eqref{eq:lim-dist-tj}. 

    Suppose now that \(N \geq 2\). 
    We may assume without loss of generality 
    that \(F_\infty \cap B _{R_2} \left( x_2 \right) 
        \neq \varnothing\), 
    hence it follows 
    \begin{equation} 
    \label{eq:lim-dist-omega2} 
    	\lim _{j\to\infty} 
        \sup _{x\in \partial \Omega _2\left( t_j \right)}
        \dist \left( 
            x, F_\infty \cap B _{R_2}\left( x_2 \right) 
        \right) = 0.
    \end{equation} 
    Let \(Q\) witness \(\Omega _2(0) \prec \Omega _1(0)\). 
    Since \(\Omega _2 \left( t_j \right) \prec 
        \Omega _1 \left( t_j \right)\) for all \(j\), 
    the only way for \eqref{eq:lim-dist-omega2} to hold 
    is if \(F_\infty \cap B _{R_2} \left( x_2 \right) 
    	= B_r \left( c_k \right)\) for some \(k\). 
    We may assume without loss of generality that \(k = 2\). 

    Let 
    \[
    	\epsilon = \dist \left( 
        	Q \left( \partial \Omega _2(0) \right), 
            \partial \Omega _1(0) 
        \right).
    \]
    Let \(0 < \delta < \frac{\epsilon }{3}\). 
    For \(j\) sufficiently large, 
    we must have that \(\Omega _2 \left( t_j \right)
        \supseteq B _{r - \delta}\left( c_2 \right)\) 
    while \(\Omega _1 \left( t_j \right)
        \subseteq B _{r + \delta } \left( c_1 \right)\). 
    From this it follows that 
    \begin{align*} 
        \dist \left( 
            Q \left( \partial \Omega _2\left( 0 \right) \right), 
            \partial \Omega _1 \left( 0 \right)
        \right) 
        & \leq \dist \left( 
            Q \left( \partial \Omega _2\left( t_j \right) \right), 
            \partial \Omega _1 \left( t_j \right)
        \right)\\ 
        & \leq 2 \delta < \epsilon \\ 
        & = \dist \left( 
            Q \left( \partial \Omega _2\left( 0 \right) \right), 
            \partial \Omega _1 \left( 0 \right)
        \right), 
    \end{align*}
    a contradiction. 

    Thus \(N = 1\) and \(F(t) = B_r \left( c_1(t) \right)\).
    But \(B_r \left( c_1(t) \right) \subseteq 
    	B _{R_1} \left( x_1 \right)\), 
    hence for any \(i = 2, \ldots, n\), 
    \(\Omega _i(t) \neq \varnothing\) implies 
    \[
    	\sup _{x\in \partial \Omega _i(t) }
        \dist \left( x, \partial F(t) \right) 
        \geq \left\lVert x_i - x_1 \right\rVert - R_1 - R_i 
        > 0
    \]
    by the disjointness assumption 
    in Theorem \ref{theorem:separation}.
    Together with Theorem \ref{theorem:julin}, 
    we conclude that \(\Omega _i(t) = \varnothing\) 
    for all \(t\) past a finite cutoff, as desired. 
\end{proof}

\section{Exponential Convergence} 
\label{sec:exponential} 

We seek to prove Theorem \ref{theorem:expo}. 
We will follow quite closely the proofs 
presented in \cite{morini2020}, \cite{julin2022}, 
and \cite{julin2024}, 
but we emphasise that our machinery provides a means 
to a locally uniform-in-\(h\) rate of convergence 
of the approximate flat flow to a sphere. 

More precisely, 
in \cite{morini2020} it was shown 
    that \(\Omega ^h(t)\) converges exponentially fast 
    to a disjoint union of balls with positive separation --- 
one ``waits'' until \(\Omega ^h(t)\) 
is close to a stationary point of the discrete scheme, 
then applies the quantitative Alexandrov theorem 
to obtain an inequality that can be Gr\"onwall-ed. 
However one cannot simply take \(h\to 0\) 
because the amount of time one has to ``wait'' varies with \(h\),
and it is not even known that \(\Omega (t)\) 
converges to a disjoint union of balls. 
In \cite{julin2022} and \cite{julin2024}, 
one can actually take the limit as \(h\to 0\) when \(d = 2, 3\) 
because the quantitative Alexandrov theorem is more robust: 
when one ``waits'' for \(\Omega ^h(t)\)  
to get ``close to a stationary point of the discrete scheme'',
the meaning of ``close'' is a lot less rigid. 

We break the proof into several subsections. 
In Subsection \ref{subsec:barycentre}, 
    we define the barycentre of a set 
    and collect a few related geometric estimates. 
In Subsection \ref{subsec:reduce}, 
    we reduce Theorem \ref{theorem:expo} 
    to a statement about the exponential convergence 
    of \(\Omega ^h(t)\) and its barycentres to a ball. 
In Subsection \ref{subsec:expo}, 
    we prove the exponential convergence of \(\Omega ^h(t)\) 
    in the appropriate sense. 

\subsection{Properties of the Barycentre} 
\label{subsec:barycentre} 

\begin{definition} 
\label{def:barycentre}
    If \(\Omega \subseteq \mathbb{R}^d\) is 
        a bounded measurable set of positive volume, 
    we define its barycentre as 
    \begin{equation} 
    \label{eq:barycentre}
        \bary ( \Omega ) :=  
        \frac{1}{\left\lvert \Omega  \right\rvert}
            \int _{\Omega } x\ dx. 
    \end{equation}
\end{definition}

Let us remark that \(\Omega \mapsto \bary(\Omega )\) 
is ``locally \(L^1\)-continuous'': 
if \(\Omega _1, \Omega _2 \subseteq B_R\left( 0 \right)\) 
    for some very large \(R\), 
then one clearly has 
\begin{equation} 
\label{eq:bary-l1-cont} 
    \left\lvert \bary\left( \Omega _1 \right) - 
    	\bary \left( \Omega _2 \right) \right\rvert 
    \leq C \left\lvert \Omega _1 \Delta \Omega _2 \right\rvert,
\end{equation}
where the \(C\) depends on the masses of the \(\Omega _i\)'s
and on the barrier \(R\). 

We will collect two finer continuity properties. 
First, 
among sets of finite perimeter \(\Omega \) with positive mass 
    and whose boundaries are radial graphs over a ball, 
\(\Omega \mapsto \bary(\Omega )\) is continuous 
with respect to the parameterising function. 

\begin{lem} 
\label{lem:bary-continuous} 
    Let \(R > 0\), \(0 < \delta < \frac{R}{2}\), 
    and \(1 \leq p \leq \infty\).
    There exists a constant \(C := C(p, d,  R)\) 
    such that whenever \(\Omega \subseteq \mathbb{R}^d\) 
    is a set of finite perimeter 
    so that \(\partial \Omega \) can be parameterised 
    by \(f : \partial B _{R}\left( x_0 \right) 
        \to (-\delta , \delta )\), 
    one has 
    \begin{equation} 
    \label{eq:bary-continuous} 
        \left\lVert \bary(\Omega ) - x_0 \right\rVert 
        \leq C \left\lVert f \right\rVert 
            _{L^p\left( \partial B_R \left( x_0 \right) \right)}.
    \end{equation}
\end{lem}

\begin{proof} 
    By translating, 
    we may assume without loss of generality that \(x_0 = 0\). 
    Integrating in spherical coordinates then yields 
    \begin{align*} 
        \bary(\Omega ) 
        &= \frac{1}{\left\lvert \Omega  \right\rvert} 
        	\int _{\mathbb{S} ^{d-1}} 
            \left( 1 + \frac{f(R \xi )}{R} \right) ^{d+1} 
            \frac{R^{d+1} \xi }{d+1}\ d \mathcal{H} ^{d-1}(\xi ) \\
        &= \frac{R}{(d+1) \left\lvert \Omega  \right\rvert} 
            \int _{\partial B_R\left( 0 \right)} 
            \left( 1 + \frac{f(x)}{R} \right) ^{d+1} 
            x\ d \mathcal{H} ^{d-1}(x).
    \intertext{Perform a first-order Taylor expansion 
    of \(t \mapsto \left( 1+t \right) ^{d+1}\):}
        \bary(\Omega)
        &= \frac{R}{(d+1)\left\lvert \Omega  \right\rvert} 
        	\int _{\partial B_R(0)} 
            \left( 
                1 + f(x) \frac{d+1}{R} + 
                    O\left( \frac{f(x)^2}{R^2} \right) 
            \right) x \ d \mathcal{H} ^{d-1}(x). 
    \intertext{The implicit constant in the \(O\) 
    depends only upon \(d\).
    By symmetry the constant term integrates to \(0\). 
    Applying the triangle inequality to the remaining \(2\) terms,
    using the assumed 
    \(\left\lVert f \right\rVert_\infty \leq \delta\) 
    for the quadratic-in-\(f\) term, 
    and applying a trivial 
    \(\left\lvert \Omega  \right\rvert \geq C(d, R)\)
    one finally arrives at } 
    	\left\lVert \bary(\Omega ) \right\rVert 
        & \leq C \left( d, R \right) 
        \left\lVert f \right\rVert 
            _{L^1 \left( \partial B_R \left( x_0 \right) \right)}. 
    \end{align*}      
    The \(L^p\) bound follows from H\"older's inequality.
\end{proof}

Second, 
we show that the ``change-of-centre'' operation is continuous 
in the ``\(C ^{0, 1}\)-plus-barycentre'' sense: 

\begin{lem} 
\label{lem:change-centre}
    Suppose \(\Omega \subseteq \mathbb{R}^d\) 
    is a set of finite perimeter 
    and \(\partial \Omega \) can be parameterised as a graph 
    of a function \(f_0\) over \(\partial B_R \left( x_0 \right)\) 
    satisfying 
    \[
    	\left\lVert f_0 \right\rVert _{
            C ^{0, 1} \left( 
                \partial B_R \left( x_0 \right)
            \right)} \leq \epsilon = \epsilon( R ).
    \] 
    Then, for all \(x_1\) 
    with \(\left\lVert x_1-x_0 \right\rVert \leq \epsilon\), 
    \(\partial \Omega \) can be parameterised 
    as a graph of some function \(f_1\) 
    over \(\partial B_R \left( x_1 \right)\), 
    and we have 
    \begin{align*} 
    	\left\lVert f_1 \right\rVert _{
            C ^{0, 1} \left( 
                \partial B_R \left( x_1 \right)
            \right)} 
        & \leq C(R) \left( 
            \left\lVert f_0 \right\rVert _{C ^{0, 1} \left( 
                \partial B_R \left( x_0 \right)
            \right)} + 
            \left\lVert x_0 - x_1 \right\rVert 
        \right), \\ 
    	\left\lVert f_1 \right\rVert _{
            H^1 \left( 
                \partial B_R \left( x_1 \right)
            \right)} 
        & \leq C(d, R) \left( 
            \left\lVert f_0 \right\rVert _{H^1 \left( 
                \partial B_R \left( x_0 \right)
            \right)} + 
            \left\lVert x_0 - x_1 \right\rVert \right). 
    \end{align*}
    Both ``constants'' depend continuously 
    on \(R\) on \((0,\infty)\).
\end{lem}

\begin{proof} 
    By Theorem \ref{theorem:reflection-iff-lipschitz}, 
    \(\Omega \) has 
    \(\mathcal{R} \left[ B_r\left( x_0 \right) \right]\)
    with \(r = \max \left( 1, \frac{R}{C_1} \right) 
    	\left\lVert f_0 \right\rVert 
        _{C ^{0,1}\left( \partial B_R\left( x_0 \right) \right)} 
    < \max \left( 1, \frac{R}{C_1} \right) \epsilon\).
    When \(\epsilon \) is sufficiently small depending on \(R\), 
    the Lipschitz bound on \(f_0\) 
        implies \(\Omega \supseteq B _{2r}\left( x_0 \right)\), 
    so the theorem does apply. 

    Let \(r' = r + \left\lvert x_1 - x_0 \right\rvert\) 
    so that \(B _{r'}\left( x_1 \right) \supseteq 
        B_r \left( x_0 \right)\). 
    Then \(\Omega \) has 
    \(\mathcal{R} \left[ B _{r'}\left( x_1 \right) \right]\). 
    Shrinking \(\epsilon \) so that 
    \(B _{2r'}\left( x_1 \right) \subseteq 
    	B _{2r + 2\epsilon }\subseteq \Omega\), 
    we may apply Theorem \ref{theorem:reflection-iff-lipschitz} 
    and deduce the graphicality of \(\partial \Omega \)
    over \(\partial B_{R'} \left( x_1 \right)\) for some \(R'\), 
    and moreover that 
    \[
    	\left\lVert f_1 \right\rVert 
        _{C ^{0, 1}\left( \partial B _{R'}\left( x_1 \right) \right)}
        \leq \left( 1 + \frac{C_2}{R} \right) r' 
        \leq C(R) \left( 
        	\left\lVert f_0 \right\rVert 
            _{C ^{0,1}\left( \partial B_R\left( x_0 \right) \right)} 
            + \left\lvert x_0 - x_1 \right\rvert
        \right). 
    \]
    Finally, the ``reference radius'' \(R'\) was chosen 
    to be between 
    \(\inf _{x\in \Omega }\left\lvert x-x_1 \right\rvert\) and 
    \(\sup _{x\in \Omega }\left\lvert x-x_1 \right\rvert\), 
    hence cannot deviate 
    by more than a constant multiple of \(\epsilon \) from \(R\). 
    We may therefore replace \(R'\) with \(R\), 
    enlarging the upper bound 
    by a large absolute constant compensatorily. 

    We may refine this argument to produce a pointwise bound 
    of the shape 
    \begin{equation} 
    \label{eq:ptwise-grad-bound}
    	\left\lvert \nabla f_1 \left( \xi _1 \right) \right\rvert
        \leq C(R) \left( \left\lvert 
            \nabla f_0\left( \xi _0 \right) 
        \right\rvert + \left\lvert x_0 - x_1 \right\rvert
        \right) 
    \end{equation}
    whenever \(\xi _i \in \partial B_R \left( x_i \right)\), 
    and with \(x_i + \left( 1 + f\left( \xi _i \right) \right) 
        \frac{\xi _i - x_i}{R}\) coinciding for \(i = 1, 2\), 
    i.e. the \(\xi _i\)'s parameterise the same point 
    on \(\partial \Omega \). 

    We assume that \(\nabla f_0 \left( \xi _0 \right)\) exists, 
    which holds for \(\mathcal{H} ^{d-1}\)-a.e. \(\xi _0\) 
    by Rademacher's theorem. 
    This pointwise-a.e. bound 
    clearly implies the claimed \(H^1\) bound.

    Fix such a pair of \(\xi _i\)'s, 
    and abbreviate \(s = 
        \left\lvert \nabla f_0 \left( \xi _0 \right) \right\rvert\).
    Then, for any \(\delta > 0\), 
    \(f_0 \left( \xi \right) > f_0 \left( \xi _0 \right) - 
    	(s + \delta ) \left\lvert \xi - \xi _0 \right\rvert\)
    for all \(\xi \in \partial B_R \left( x_0 \right)\) 
        sufficiently close to \(\xi _0\). 
    Define the auxiliary function 
    \[
        g_0 (\xi ) = \max \left( 
            f_0 \left( \xi _0 \right) - 
            (s + \delta ) \left\lvert\xi-\xi _0 \right\rvert, 
            f_0 \left( \xi _0 \right) - \delta. 
        \right). 
    \]
    Since \(g_0\) is the maximum of two Lipschitz functions, 
    we find that 
    \[
    	\left\lVert g_0 \right\rVert 
        _{C ^{0, 1}\left( \partial B_{R'}\left( x_0 \right) \right)}
        \leq s + 2 \delta, 
    \]
    where \(R' = f_0 \left( \xi _0 \right)\). 
    Thus, 
    shrinking \(\epsilon \) again if necessary 
    and assuming \(\delta < \epsilon \), say, 
    we may apply the \(C ^{0, 1}\) bound to \(g_0\). 
    If \(\Omega '\) is the region bounded by the graph of \(g_0\), 
    then \(\partial \Omega '\) is expressible 
    as the graph of some function \(g_1\) 
    over \(\partial B_{R'} \left( x_1 \right)\) with 
    \[
    	\left\lVert g_1 \right\rVert 
            _{C ^{0,1} \left( 
                \partial B_{R'}\left( x_1 \right) 
            \right)} 
        \leq C(R') \left( 
            \left\lVert g_0 \right\rVert 
            _{C ^{0, 1}\left( 
                \partial B_{R'}\left( x_0 \right) 
            \right)} + \left\lvert x_0 - x_1 \right\rvert \right) 
        \leq C(R') \left( s + 2 \delta + 
            \left\lvert x_0 - x_1 \right\rvert 
        \right).
    \]
    Note now that the graphs of \(f_0\) and \(g_0\) are ordered 
        near \(\xi _0\),
    hence so too are the graphs of \(f_1\) and \(g_1\) 
        near \(\xi _1\).
    This in particular means 
    that for \(\xi \) sufficiently close to \(\xi _1\), 
    letting \(s' = C(R') \left( 
        s + 3 \delta + \left\lvert x_0 - x_1 \right\rvert\right)\),
    \[ 
    	f_1 \left( \xi \right) 
        \geq g_1\left( \xi  \right) 
        \geq g_1 \left( \xi _1 \right) - 
            s' \left\lvert \xi - \xi _1 \right\rvert 
        = f_1 \left( \xi _1 \right) - 
            s' \left\lvert \xi - \xi _1 \right\rvert.
    \]
    Finally, using this we conclude that 
    \[ 
    	\left\lvert \nabla f_1 \left( \xi _1 \right) \right\rvert 
        \leq s' 
        = C \left( R' \right) \left( 
        	s + 3 \delta + \left\lvert x_0 - x_1 \right\rvert 
        \right) 
        \leq C(R) \left( 
        	\left\lvert \nabla f_0 \left( x_0 \right) \right\rvert
            + \left\lvert x_0 - x_1 \right\rvert 
            + 3 \delta  
        \right).
    \]
    Note we may replace \(R'\) with \(R\) 
    because this constant varies continuously with \(R\) 
    and \(R' = f_0 \left( \xi _0 \right)\) is close to \(R\). 
    Since \(\delta > 0\) may be taken arbitrarily small,
    we conclude the pointwise a.e. gradient bound 
    	\eqref{eq:ptwise-grad-bound} 
        and thus the asserted \(H^1\) bound. 
\end{proof}

Let us remark that this is by no means an efficient proof: 
one may perform a change of variables 
and conclude both bounds in one fell swoop. 
We choose to present this proof 
because it highlights 
how one may use the reflection properties 
of Section \ref{sec:geometry} 
to ``transmit'' surprisingly fine geometric data.

\subsection{Reduction to Approximate Flat Flows} 
\label{subsec:reduce} 

To prove Theorem \ref{theorem:expo}, 
we will first demonstrate that \(\partial \Omega (t)\) 
is a small \(H^1\) graph over its barycentre 
with uniformly bounded \(C ^{0, 1}\) norm, 
then argue that the barycentres converge exponentially fast 
to some limit, which determines \(B_\infty\). 
The \(C ^{0, \alpha }\) convergence then follows 
from a standard interpolation argument. 
The \(H^1\) exponential decay, 
the \(C ^{0, 1}\) bound, 
and the exponential convergence of the barycentres 
can all be inherited from the approximate flat flows: 

\begin{prop} 
\label{prop:discrete-expo} 
    Fix \(2 \leq d \leq 7\) 
    and \(\Omega (0) \subseteq \mathbb{R}^d\)
    with mass \(\left\lvert \Omega (0) \right\rvert = m\). 
    Suppose \(\Omega (0)\) satisfies the assumptions 
    of Theorem \ref{theorem:expo}.
    There exists a constant \(C = C(d, m)\) 
    with the following property:

    For all \(T > 0\) 
    and all \(h > 0\) sufficiently small depending on \(T\), 
    there exist functions \(f^h(t)\) 
    such that \(\partial \Omega ^h\) is the graph of \(f^h(t)\) 
    over \(\partial B_R \left( b^h(t) \right)\) 
    and so that 
    \begin{align} 
    \label{eq:discrete-lip} 
    	\left\lVert f^h_t \right\rVert _{
            C^{0,1} \left( 
                \partial B_R \left( b^h(t) \right) 
            \right)} 
        &\leq C \epsilon _0, \\ 
    \label{eq:discrete-h1} 
    	\left\lVert f^h_t \right\rVert _{
            H^{1} \left( 
                \partial B_R \left( b^h(t) \right) 
            \right)} 
        &\leq C e ^{-t/C}
    \intertext{for all \(0 \leq t \leq T\). In addition, }
    \label{eq:discrete-bary}
    	\left\lVert b^h(t) - b^h(s) \right\rVert 
        & \leq \min \left( C e ^{-t/C} , C \epsilon _0 \right) 
    \end{align}
    for all \(0 \leq t < t+h \leq s \leq T\).
\end{prop}

\begin{proof}[Proposition \ref{prop:discrete-expo} 
implies Theorem \ref{theorem:expo}.] 
    With \(\Omega(0)\) as in the assumptions 
    of Theorem \ref{theorem:expo}, 
    we let \(\Omega (t)\) be a flat flow solution 
    starting from \(\Omega (0)\); 
    we may express it as a pointwise-\(L^1\) limit 
    of some approximate flat flows 
    \(\Omega ^{h_k}(t)\), \(h_k\searrow 0\). 

    By Theorem \ref{theorem:one-stable}, 
    \(\partial \Omega (t)\) is the graph of some function \(f_t\)
    over a ball \(\partial B _{R(t)}\left( x_0 \right)\) 
    with small Lipschitz norm. 
    We may take \(R(t) = R\) for all \(t\) --- 
    \(\partial \Omega (t)\) must intersect 
        \(\partial B_R\left( x_0 \right)\) 
    (lest it violate \(\left\lvert \Omega (t) \right\rvert = m\)), 
    and when \(\epsilon _0\) is sufficiently small, 
    this operation does not change the Lipschitz norm 
    by more than a constant factor. 

    Let \(b(t) = \bary \left( \Omega (t) \right)\). 
    Since \(\left\lvert \Omega (t) \right\rvert = m\) 
    for all times \(t \geq 0\), 
    we have by the \(L^1\) continuity of \(\bary\) 
        \eqref{eq:bary-l1-cont}
    and the uniform-in-\(h\) boundedness of \(\Omega ^{h_k}(t)\) 
        (cf. Theorem \ref{theorem:discrete-order}) 
    that \(b(t) = \lim _{k\to\infty} b ^{h_k}(t)\) 
    for all times \(t > 0\); 
    moreover the limit 
        \(b(\infty):=\lim _{t\to\infty} b(t)\) exists,
    and one has \(\left\lVert b(t) - b(\infty) \right\rVert 
    	\leq C e ^{-t/C }\) by \eqref{eq:discrete-bary}. 
    
    Fix a time \(0 \leq t\) and let \(T \geq t\). 
    By \eqref{eq:discrete-h1} and Lemma \ref{lem:change-centre}, 
    we have for \(k\) sufficiently large that 
    \begin{equation*} 
        \left\lVert f_t ^{h_k} \right\rVert
            _{H^1\left( \partial B_R\left( b(t) \right) \right)}
        \leq C \left( 
            \left\lVert f_t ^{h_k} \right\rVert 
        	_{H^1\left( 
                \partial B_R\left( b ^{h_k}(t) \right) 
            \right)} 
            + \left\lVert b ^{h_k}(t) - b(t) \right\rVert 
        \right)
        \leq C\left(  
            e ^{-t/C}+\left\lVert b ^{h_k}(t) - b(t) \right\rVert
        \right).
    \end{equation*}
    Since \(\Omega ^{h_k}(t)\to \Omega (t)\) in \(L^1\), 
    \(f ^{h_k}_t \to f_t\) at least pointwise a.e. 
    Note that Lemma \ref{lem:change-centre} applies 
    once \(\epsilon _0\) is sufficiently small 
    because of the uniform-in-\(h\) Lipschitz bound 
        on \(f ^{h_k}_t\) \eqref{eq:discrete-lip} 
    and the uniform control 
        of the barycentres \eqref{eq:discrete-bary}.
    \(\left\lbrace f ^{h_k}_t \right\rbrace _{k\in \mathbb{N}}\) 
    is weakly precompact in \(H^1\); 
    by the weak lowersemicontinuity of the norm we find 
    \begin{align*} 
        \left\lVert f_t \right\rVert 
        	_{H^1\left( \partial B_R\left( b(t) \right) \right)}
        & \leq \liminf _{k\to\infty} 
            \left\lVert f ^{h_k}_t \right\rVert
            _{H^1\left( \partial B_R\left( b(t) \right) \right)} \\
        & \leq C e ^{-\frac{t}{C}}.
    \end{align*}
    Setting \(B_\infty := B_R \left( b(\infty) \right)\) 
    and applying Lemma \ref{lem:change-centre} again 
    yields immediately \eqref{eq:h1-expo}. 
    
    Finally, \eqref{eq:calpha-expo} follows 
    from a standard interpolation argument: 
    interpolating \eqref{eq:lipschitz-bound} and \eqref{eq:h1-expo} 
    gives exponential decay 
        in \(W ^{1, p} \left( \partial B_\infty \right)\)
    with rate depending on \(2 \leq p < \infty\). 
    Morrey's inequality then implies the \(C ^{0, \alpha }\) decay.
\end{proof}

\subsection{Exponential Convergence of the Approximate Flat Flows} 
\label{subsec:expo} 

We now aim to prove Proposition \ref{prop:discrete-expo}. 
We'll begin by collecting some necessary ingredients. 
First is a general quantitative Alexandrov inequality, 
which functions in this context as a \L{}ojasiewicz inequality 
for the perimeter functional near the global minimum. 

\begin{theorem}[\cite{morini2020}, Theorem 1.3] 
\label{theorem:qa-inequality}
    For each dimension \(d\), 
    there exists a \(\delta > 0\) depending on \(d\) 
    with the following property: 
    Suppose \(\Omega \subseteq \mathbb{R}^d\) is a set 
    so that \(\partial \Omega \) can be parameterised 
    by some \(C^1\cap H^2\) function \(f\) on \(\partial B_1(0)\). 
    If \(\left\lVert f \right\rVert 
        _{C^1\left( \partial B_1(0) \right)} < \delta \), 
    \(\bary(\Omega) = 0\), 
    and \(\left\lvert \Omega  \right\rvert = \omega _d\), 
    then
    \begin{equation} 
    \label{eq:qa-inequality}
        \left\lVert f \right\rVert 
            _{H^1\left( \partial B_1(0) \right)}
        \leq C(d) \left\lVert 
        	H _{\partial \Omega} - \overline{H} _{\partial \Omega} 
        \right\rVert _{L^2(\partial \Omega )}. 
    \end{equation}
\end{theorem}

We remark that a similar inequality holds 
when the ``reference ball'' is of arbitrary radius by rescaling; 
in this case the constant \(C\) will also depend 
    on the radius or mass, 
but can be made uniform on compact subsets of \((0,\infty)\). 

To retroactively justify the name 
``\L{}ojasiewicz inequality for \(\Per\)'', 
we next show that the \(H^1\) norm is comparable
to the perimeter difference with a ball of appropriate mass. 

\begin{lem} 
\label{lem:h1-per} 
    Let \(R > 0\).
    There exist dimensional constants \(\delta(R) , C(R) > 0\) 
    varying continuously with respect to \(R\)
    with the following property: 
    Suppose \(\Omega \) is the region bounded 
    by the graph of a function \(f\) over \(\partial B_R(0)\), 
    that \(\bary(\Omega ) = 0\), 
    \(\left\lvert \Omega  \right\rvert 
        = \left\lvert B_R(0) \right\rvert\), 
    and \(\left\lVert f  \right\rVert 
        _{C ^{0,1}\left( \partial B_R(0) \right)} < \delta\).
    Then 
    \begin{equation} 
    \label{eq:h1-per}
        \frac{1}{C} \left\lVert f \right\rVert 
        	_{H^1\left( \partial B_R(0) \right)}^2 
        \leq \Per(\Omega ) - \Per \left( B_R(0) \right) 
        \leq C \left\lVert f \right\rVert 
        	_{H^1 \left( \partial B_R(0) \right)}^2.
    \end{equation}
\end{lem}

\begin{proof} 
    We first show this for \(R = 1\). 
    We will abbrevative \(B_1 = B_1(0)\) for brevity. 
    Upon integrating in spherical coordinates, we have 
    \begin{align} 
        0 = \bary(\Omega ) = \int _{\Omega } x\ dx 
        &= \int _{\partial B_1} \int _{0}^{1 + f(\xi )} 
        	r^d \xi\ dr\ d \mathcal{H} ^{d-1}(\xi ). \nonumber \\ 
    \intertext{Integrating, Taylor expanding, 
        and rearranging yields}
    \label{eq:sphere-harm-1-proj}
        \int _{\partial B_1} f(\xi) \xi\ d \mathcal{H} ^{d-1}(\xi)
        &= \int _{\partial B_1} \left( 
            \frac{d-1}{2} f(\xi )^2 + O_d \left( f(\xi )^3 \right) 
        \right)\xi\ d \mathcal{H} ^{d-1}(\xi ). 
    \end{align}
    Likewise, rewriting the volume of \(\Omega \) 
    in spherical coordinates gives 
    \begin{align} 
        \left\lvert B_1 \right\rvert 
        = \left\lvert \Omega  \right\rvert 
        &= C_d \int _{\partial B_1} 
            \left( 1 + f(\xi ) \right)^d d \mathcal{H} ^{d-1}(\xi ).
        \nonumber
    \intertext{
        \(C_d\) is just some dimensional constant.
        A Taylor expansion yields 
    } 
        \left\lvert B_1 \right\rvert 
        &= \left\lvert B_1 \right\rvert + C_d \int _{\partial B_1} 
        \left( 
            d f(\xi ) + \frac{d(d-1)}{2} f(\xi )^2 
            + O_d \left( f(\xi )^3 \right) 
        \right) d \mathcal{H} ^{d-1}(\xi ).\nonumber 
    \intertext{Upon rearranging, we find }
    \label{eq:sphere-harm-0-proj}
        \int _{\partial B_1} f(\xi ) d \mathcal{H} ^{d-1}(\xi )
        &= \left( -\frac{d-1}{2} + O_d(\delta ) \right) 
        	\int _{\partial B_1} 
            f(\xi )^2 d \mathcal{H} ^{d-1}(\xi ).
    \end{align}
    Projecting \(f\) onto and away 
    from the first two eigenspaces of the spherical Laplacian, 
    using \eqref{eq:sphere-harm-0-proj} 
        and \eqref{eq:sphere-harm-1-proj} 
        to control the size of the smallest projections, 
    and noting that the third eigenvalue is \(2d\), 
    one therefore finds that 
    \begin{equation} 
    \label{eq:grad-l2-lb}
        \left\lVert \nabla f \right\rVert 
            _{L^2}\left( \partial B_1 \right)
        \geq \left( 2d - O_d(\delta ) \right) 
            \left\lVert f \right\rVert 
            _{L^2\left( \partial B_1 \right)}.
    \end{equation}

    Next, we Taylor expand the area formula to oblivion: 
    \begin{align*} 
        \Per(\Omega ) 
        &= \int _{\partial B_1} (1+f) ^{d-1} 
            \sqrt{1 + \left( 
                \frac{\left\lvert \nabla f \right\rvert}{1+f} 
            \right)^2} d \mathcal{H} ^{d-1} \\ 
        &= \int _{\partial B_1} \left( 
            1 + (d-1) f + \frac{(d-1)(d-2)}{2} f^2 + 
                O\left( f^3 \right)
         \right) \left( 
         	1 + \frac{1}{2} \left\lvert \nabla f \right\rvert^2 
            + O \left( 
                \left\lvert \nabla f \right\rvert^2 f 
                + \left\lvert \nabla f \right\rvert^4
            \right) 
        \right) d \mathcal{H} ^{d-1} \\ 
        &= \Per \left( B_1 \right) + \int _{\partial B_1} \left( 
        	(d-1)f + \frac{(d-1)(d-2)}{2}f^2 + 
            \frac{1}{2} \left\lvert \nabla f \right\rvert^2 + 
            O \left( 
                f^2 + \left\lvert \nabla f \right\rvert^2  
            \right) \delta  
        \right) d \mathcal{H} ^{d-1}. 
    \intertext{Using \eqref{eq:sphere-harm-0-proj}, this becomes} 
        \Per(\Omega)
        &= \Per \left( B_1 \right) + \int _{\partial B_1} \left( 
        	- \frac{d-1}{2} f^2 + \frac{1}{2} 
            	\left\lvert \nabla f \right\rvert^2
        \right) + O \left( 
            \left\lVert f \right\rVert 
            _{H^1 \left( \partial B_1 \right)}^2
        \right) \delta. 
    \end{align*}
    Finally, 
    the triangle inequality yields the asserted upper bound
    and \eqref{eq:grad-l2-lb} yields the asserted lower bound. 
    Rescaling gives the result for general radii. 
\end{proof}

Note that these estimates are sensitive 
to both the ``reference radius'' and the volume of the sets. 
However, 
the mass in approximate flat flows may deviate slightly, 
while the reference radii in Proposition \ref{prop:discrete-expo} 
    are unchanging. 
This loose discrepancy can be ameliorated 
by simply bounding the number of times these deviations occur. 

\begin{lem}[\cite{mugnai2016}, Corollary 3.4.5] 
\label{lem:bad-mass-bound}
    Fix any dimension \(d\geq 2\). 
    For any \(T > 0\) and 
    all \(h > 0\) sufficiently small depending on \(T\), 
    given initial data \(\Omega (0) \subseteq \mathbb{R}^d\) 
    with \(\left\lvert \Omega (0) \right\rvert = m\), 
    there exists a constant \(C\) depending on 
    \(T\), \(d\), \(m\), and \(\Per \left( \Omega (0) \right)\) 
    such that 
    \begin{equation} 
    \label{eq:bad-mass-bound}
        N _{h, T} := \left\lvert \left\lbrace
            k\in \mathbb{N} : 
            kh \leq T, 
            \left\lvert \Omega^{h,k} \right\rvert \neq m     
        \right\rbrace \right\rvert \leq C. 
    \end{equation}
\end{lem}

We are almost ready 
for the proof of Proposition \ref{prop:discrete-expo}. 
The proof happens in 2 steps: 
first, we show that the energy excesses 
\[
	\mathcal{E}_h \left( \Omega ^{h, k} \right) 
    := \Per \left( \Omega ^{h, k} \right) - \Per \left( B_R \right)
        + \frac{1}{\sqrt h} \left\lvert 
        	\left\lvert \Omega ^{h,k} \right\rvert -m
        \right\rvert
\]
decay exponentially.
Here \(R\) is chosen so that \(\left\lvert B_R \right\rvert = m\).
Together with Lemma \ref{lem:h1-per}, 
this is strong enough to conclude the \(H^1\) exponential decay. 
In the intermediate steps, 
one uses the dissipations 
\begin{equation} 
\label{eq:dissipation}
    \mathcal{D}_h \left( \Omega ^{h, k}, \Omega ^{h, k+1} \right) 
    := \frac{1}{h}\int _{\Omega ^{h, k} \Delta \Omega ^{h, k+1}} 
    	\dist \left( x, \partial \Omega ^{h, k} \right) dx 
\end{equation}
with the quantitative Alexandrov inequality 
(Theorem \ref{theorem:qa-inequality}) 
and the following estimate relating it to the discrete velocity:

\begin{lem}[\cite{mugnai2016}, Paragraph following Equation (3.25)]
\label{lem:diss-vel}
    For all \(h > 0\) and \(k\in \mathbb{N}\), it holds that 
    \begin{equation} 
    \label{eq:diss-vel}
        \int _{\partial \Omega ^{h, k+1}} 
            \dist \left( x, \partial \Omega ^{h, k} \right)^2\ 
            d \mathcal{H} ^{d-1}(x) 
        \leq C(d) \int _{\Omega ^{h, k} \Delta \Omega ^{h, k+1}} 
        	\dist \left( x, \partial \Omega ^{h, k} \right) dx.
    \end{equation}
\end{lem}

Afterwards, we use the dissipations as a proxy 
to obtain the exponential convergence 
of \(b^h(t)\to b^h(\infty)\). 

Let us fix a time horizon \(T\)
and consider an arbitrary \(h > 0\) for now. 
We start with the trivial inequality 
\(\mathcal{F}_h \left( \Omega ^{h, k}, \Omega ^{h, k} \right)
	\geq \mathcal{F}_h \left( 
    	\Omega ^{h, k+1}, \Omega ^{h, k} 
    \right)\)
by the energy-minimality of \(\Omega ^{h, k+1}\). 
Expanding and rearranging yields the dissipation inequality 
\begin{multline} 
\label{eq:diss-inequality}
    \mathcal{D}_h \left( \Omega ^{h, k}, \Omega ^{h, k+1} \right)
    \leq \Per \left( \Omega ^{h, k} \right) - 
        \Per \left( \Omega ^{h, k+1} \right) + 
        \frac{1}{\sqrt h} \left( 
            \left\lvert 
                \left\lvert \Omega ^{h, k} \right\rvert - m 
            \right\rvert - \left\lvert 
            	\left\lvert \Omega ^{h, k+1} \right\rvert - m 
            \right\rvert
        \right) \\
    = \mathcal{E}_h \left( \Omega ^{h,k} \right) 
    	- \mathcal{E}_h \left( \Omega ^{h,k+1} \right). 
\end{multline}
for any \(k\in \mathbb{N}\).

Whenever \(\left\lvert \Omega ^{h,k+1} \right\rvert\neq m\), 
we have by the positivity of \(\mathcal{D}_h\) in the above
that \(\mathcal{E}_h \left( \Omega ^{h, k+1} \right) 
	\leq \mathcal{E}_h \left( \Omega ^{h,k} \right)\).
But whenever \(\left\lvert \Omega ^{h,k} \right\rvert = m\), 
we can do better. 

We write \(b ^{h, k} := \bary \left( \Omega ^{h, k} \right)\). 
We let \(g ^{h, k}\) parameterise \(\partial \Omega ^{h,k}\) 
as a graph over \(\partial B_{R(t)} \left( x_0 \right)\). 
By Corollary \ref{cor:discrete-biggest}, 
\(g ^{h, k}\) always exists 
and has Lipschitz norm at most \(C \epsilon _0\). 
By Lemma \ref{lem:bary-continuous}, 
we know \(b ^{h, k} - b ^{h, 0}\) is bounded, 
hence by Lemma \ref{lem:change-centre}, 
we may parameterise \(\partial \Omega ^{h, k}\) 
as the graph of some function \(f ^{h, k}\) 
over \(\partial B _{R(t)} \left( b ^{h, k} \right)\) 
for all \(k\in \mathbb{N}\). 
Finally, when \(h\) is sufficiently small, 
and when \(\left\lvert \Omega ^{h, k} \right\rvert = m\), 
we must have that \(\partial \Omega ^{h, k}\) 
intersects \(\partial B_R \left( b ^{h,k } \right)\), 
hence we may reparameterise \(\partial \Omega ^{h, k}\) 
as a graph over \(\partial B _{R}\left( b ^{h, k} \right)\) 
instead of \(R(t)\) without changing the Lipschitz norm 
of \(f ^{h,k }\) by more than a constant factor. 
The result and the point is that for all times \(t\) 
\(\Omega ^h(t)\) is the graph of a function \(f^h_t\) 
over a ball of a fixed radius 
    \(\partial B_R\left( b ^{h}(t) \right)\) with 
\begin{equation} 
\label{eq:lipschitz-bound}
    \left\lVert f^h_t \right\rVert _{C ^{0, 1}\left( 
        \partial B_R\left( b ^{h,k} \right) 
    \right)} \leq C(d, R) \epsilon _0.
\end{equation}
Together with the regularity 
afforded by Proposition \ref{prop:minimiser-regular}, 
we may start applying the quantitative Alexandrov inequality. 

We have that 
whenever \(\left\lvert \Omega ^{h,k+1} \right\rvert = m\), 
we can apply Lemma \ref{lem:h1-per} by \eqref{eq:lipschitz-bound}
followed by Theorem \ref{theorem:qa-inequality}: 
\begin{align*} 
    \mathcal{E}_h \left( \Omega ^{h, k+1} \right) 
    &= \Per \left( \Omega ^{h,k+1} \right) 
        -\Per \left( B_R \right) \\ 
    &\leq C(d, R) \left\lVert f ^{h, k+1} \right\rVert
    	_{C ^{0, 1} \left(
            \partial B_R \left(b ^{h,k+1} \right)
        \right)} \\ 
    & \leq C(d, R) \left\lVert 
    	H _{\partial \Omega ^{h,k+1}} - 
        \overline{H} _{\partial \Omega ^{h,k+1}} 
    \right\rVert _{L^2 \left( \partial \Omega ^{h, k+1} \right)}\\
    & \leq C(d, R) \left\lVert 
    	H _{\partial \Omega ^{h, k+1}} - \lambda ^{h, k+1} 
    \right\rVert _{L^2 \left( \partial \Omega ^{h,k+1} \right)}.
\intertext{
    Now use the Euler-Lagrange equation \eqref{eq:discrete-lambda}
    and Lemma \ref{lem:diss-vel}, 
    followed by the dissipation inequality 
        \eqref{eq:diss-inequality}: 
} 
    \mathcal{E}_h \left( \Omega ^{h, k+1} \right) 
    & \leq \frac{C(d, R)}{h} \mathcal{D}_h \left( 
    	\Omega ^{h, k}, \Omega ^{h,k+1} 
    \right) \\ 
    & \leq \frac{C(d, R)}{h} \left( 
    	\mathcal{E}_h \left( \Omega ^{h, k} \right) - 
        \mathcal{E}_h \left( \Omega ^{h,k+1} \right) 
    \right).
\end{align*}

We therefore conclude the iterable inequality 
\begin{align} 
\label{eq:iter-decay}
    \mathcal{E}_h \left( \Omega ^{h, k+1} \right) 
    & \leq \left( 1 + \frac{h}{C(d, R)} \right) ^{-1}
    	\mathcal{E} _h \left( \Omega ^{h, k} \right) 
    && \textrm{whenever }
        \left\lvert \Omega ^{h,k} \right\rvert = m, \\ 
\label{eq:iter-trivial}
    \mathcal{E}_h \left( \Omega ^{h,k+1} \right)
    & \leq \mathcal{E}_h \left( \Omega ^{h,k} \right)
    && \textrm{otherwise.}
\end{align}
Noting Lemma \ref{lem:bad-mass-bound}, 
for any fixed \(k\) with \(kh < T\)
we may iterate \eqref{eq:iter-decay} at least \(k - C\) times 
and apply instead \eqref{eq:iter-trivial} the remaining \(C\) times
with no penalty at all. 
We therefore get the decay estimate 
\[
    \mathcal{E}_h \left( \Omega ^{h, k} \right) 
    \leq \left( 1 + \frac{h}{C (d, R)} \right) ^{C - k} 
    	\mathcal{E}_h\left( \Omega ^{h, 0} \right) 
    \leq C \exp \left( - \frac{kh}{C(d, R)} \right), 
\]
or written another way 
\begin{equation} 
\label{eq:excess-decay}
    \mathcal{E}_h \left( \Omega ^h(t) \right)
        \leq C \exp \left( -\frac{t}{C} \right).
\end{equation}

We can now deduce the \(H^1\) estimate. 
Let us choose \(R^h(t)\) so that 
\(\left\lvert B _{R^h(t)} \right\rvert 
    = \left\lvert \Omega^h (t) \right\rvert\); 
then we have for \(0 \leq t \leq T\)
\begin{align*} 
    \left\lVert f ^{h}(t) \right\rVert 
        _{H^1 \left( 
            \partial B _{R^h(t)} \left( b^h(t) \right) 
        \right)} 
    & \leq \Per \left( \Omega ^h(t) \right) - 
    	\Per \left( B _{R^h(t)} \right). 
\intertext{Using elementary continuity properties, we get }
    \left\lVert f ^{h}(t) \right\rVert 
        _{H^1 \left( 
            \partial B _{R^h(t)} \left( b^h(t) \right) 
        \right)} 
    & \leq \Per \left( \Omega ^h(t) \right) - 
        \Per \left( B_R \right) + O \left( 
        	\left\lvert R^h(t) - R \right\rvert 
        \right) \\ 
    & \leq \mathcal{E}_h \left( \Omega ^h(t) \right) 
    	+ O \left( \left\lvert 
            \left\lvert \Omega ^h(t) \right\rvert - m \right\rvert 
        \right) \\ 
    & \leq C e ^{-t/C } + O \left( \sqrt h \right) \\ 
    & \leq C e ^{-t/C}, 
\end{align*}
where the last line follows upon choosing \(h\) sufficiently small
based on \(T, d, R, \Omega (0)\). 

It only remains to show the exponential convergence 
of the barycentres to some limit. 
For this, we will control the ``drift'' of the barycentres 
by the dissipations to get exponential convergence. 

\begin{lem} 
\label{lem:tubular}
    Fix any dimension \(d\). 
    For all \(R > 0\) 
    and \(\epsilon > 0\) sufficiently small depending on \(R\), 
    there exists a constant \(C := C(d, \epsilon , R)\)
    with the following property. 

    Let \(\Omega \subseteq \mathbb{R}^d\) 
    so that \(\partial \Omega \) can be parameterised as the graph 
    of a function \(f\) over \(\partial B_R \left( x_0 \right)\) 
    satisfying \(\left\lVert f \right\rVert 
        _{C ^{0, 1} \left( 
            \partial B_R \left( x_0 \right) 
        \right)} 
        < \epsilon.\)
    Then, for all \(\delta > 0\) sufficiently small 
        depending only on \(\epsilon \) and \(R\), 
    one has
    \begin{equation} 
    \label{eq:tubular}
        \left\lvert 
            \mathcal{N}_ \delta \left( \partial \Omega  \right) 
        \right\rvert \leq C \delta. 
    \end{equation}
\end{lem}

\begin{proof} 
    We will abuse notation a bit: 
    for \(\xi \in \mathbb{S} ^{d-1}\), 
    we will abbreviate \(f(\xi ) = f\left( x_0 + R \xi  \right)\).

    We claim that 
    \begin{equation} 
    \label{eq:fat-tube}
        \mathcal{N}_ \delta (\partial \Omega ) 
        \subseteq \left\lbrace 
        	x_0 + t \xi : 
            \left\lvert 
                t - \left( R + f\left( \xi\right) \right) 
            \right\rvert < C_ \epsilon \delta 
        \right\rbrace =: \mathcal{N}'_ \delta ( \partial \Omega)
    \end{equation}
    whenever \(\delta >0\) is sufficiently small 
        depending on \(R\) and \(\epsilon \). 
    To show this, 
    it suffices to show that whenever \(y\in \partial \Omega \), 
    one has \(B_ \delta (y) \subseteq 
        \mathcal{N}'_ \delta \left( \partial \Omega  \right)\).
    We may express \(y = x_0 + (R + f(\xi )) \xi \). 
    If \(\xi '\in \mathbb{S} ^{d-1}\) is such that the ray 
    \(\left\lbrace x_0 + t \xi ' : t \geq 0 \right\rbrace\) 
    intersects \(B_ \delta (y)\), 
    then by elementary trigonometry 
    \(\left\lvert \xi - \xi ' \right\rvert \leq C \frac{\delta }{R}\) 
    (this \(C\) depends on \(\epsilon\) and \(R\)), 
    hence \(\left\lvert f(\xi ) - f\left( \xi ' \right) \right\rvert
    	\leq C \epsilon \delta \). 
    Finally, the segment 
    \(\left\lbrace x_0 + t \xi ' : 
    	\left\lvert t - f(\xi ) \right\rvert 
        \leq \left( 10 + C \epsilon  \right) \delta  
    \right\rbrace\) contains the segment 
    \(\left\lbrace x_0 + t \xi ' : t \geq 0 \right\rbrace 
        \cap B_ \delta (y)\). 
    Taking the union over all such \(\xi '\) yields 
    \(\mathcal{N}'\left( \partial \Omega  \right) 
    	\supseteq B_ \delta (y)\), 
    and since \(y\) was arbitrary \eqref{eq:fat-tube} follows. 

    Now \eqref{eq:fat-tube} implies \eqref{eq:tubular}: 
    integrating in spherical coordinates, one has 
    \begin{align*} 
        \left\lvert 
            \mathcal{N}_ \delta (\partial \Omega) 
        \right\rvert & \leq \left\lvert 
        	\mathcal{N}_ \delta '(\partial \Omega ) 
        \right\rvert \\ 
        & = \int _{\mathbb{S} ^{d-1}} \int _{0}^{\infty} 
        	\chi _{\mathcal{N}'_ \delta (\partial \Omega )} 
                \left( x_0 + r \xi  \right)
            r ^{d-1}\ dr\ d \mathcal{H} ^{d-1}(\xi ) \\ 
        &= \int _{\mathbb{S} ^{d-1}} 
        \int _{R + f(\xi ) - C_ \epsilon \delta }
            ^{R+f(\xi )+C_ \epsilon \delta }
                r ^{d-1}\ dr\ d \mathcal{H} ^{d-1}(\xi ) \\ 
        &= \frac{R^d}{d}\int _{\mathbb{S} ^{d-1}} \left( 
        	\left( 
                1 + \frac{f(\xi ) + C_ \epsilon \delta }{R} 
            \right)^d - \left( 
            	1+ \frac{f(\xi )- C_ \epsilon \delta }{R} 
            \right)^d 
        \right) d \mathcal{H} ^{d-1}(\xi ) \\ 
        & \leq \frac{R^{d-1}}{d} \int _{\mathbb{S} ^{d-1}} 
        	C(\epsilon , d) \delta \ d \mathcal{H} ^{d-1}(\xi ).
    \end{align*}
    The last inequality is by the mean value theorem; 
    \eqref{eq:tubular} follows. 
\end{proof}

\begin{lem} 
\label{lem:bary-diss}
    There exists a constant 
    \(C := C \left( m, d, \epsilon _0, x_0 \right)\) 
    such that for all \(h\) sufficiently small 
        and all \(k\in \mathbb{N}\),
    \begin{equation} 
    \label{eq:bary-diss}
        \left\lVert b ^{h, k} - b ^{h, k+1} \right\rVert
        \leq C \sqrt { 
            h \mathcal{D}_h \left(
                \Omega ^{h, k}, \Omega ^{h, k+1} 
            \right) 
        }.
    \end{equation}
\end{lem}   

\begin{proof} 
    By applying the triangle inequality several times, 
    we may bound the left-hand side by 
    \begin{equation} 
    \label{eq:lhs-decomp} 
        \left\lVert b ^{h, k} - b ^{h, k+1} \right\rVert 
        \leq \frac{1}{\left\lvert \Omega ^{h, k} \right\rvert} 
        	\int _{\Omega ^{h,k} \Delta \Omega ^{h, k+1}} 
            	\left\lVert x \right\rVert dx + 
            \left\lvert 
            	\left\lvert \Omega ^{h, k} \right\rvert - 
                \left\lvert \Omega ^{h, k+1} \right\rvert 
            \right\rvert \cdot 
            \frac{\left\lVert b ^{h, k+1} \right\rVert}
                {\left\lvert \Omega ^{h, k} \right\rvert}.
    \end{equation}
    We know that \(\left\lVert x \right\rVert\) 
    can be uniformly bounded independently of \(h\) and \(t\)  
    as \(x\) ranges over \(\Omega ^h(t)\); 
    similarly we have a uniform bound 
    on \(\left\lVert b ^{h, k+1} \right\rVert\). 
    Likewise, when \(h\) is sufficiently small, 
    one has a uniform lower bound on the masses 
    \(\left\lvert \Omega ^{h, k} \right\rvert\) 
    and \(\left\lvert \Omega ^{h, k+1} \right\rvert\). 
    Using the elementary bound 
    \[ 
    	\left\lvert 
        	\left\lvert \Omega ^{h, k} \right\rvert - 
            \left\lvert \Omega ^{h, k+1} \right\rvert 
        \right\rvert \leq \left\lvert 
        	\Omega ^{h, k} \Delta \Omega ^{h,k+1} 
        \right\rvert,
    \]
    we may reduce \eqref{eq:lhs-decomp} to 
    \begin{equation} 
    \label{eq:lhs-symm-diff}
        \left\lVert b ^{h, k} - b ^{h,k+1} \right\rVert 
        \leq C \left\lvert 
            \Omega ^{h,k} \Delta \Omega ^{h,k+1} 
        \right\rvert. 
    \end{equation}
    Let us abbreviate 
        \(D = \Omega ^{h, k} \Delta \Omega ^{h, k+1}\).
    For a small positive parameter \(\delta \), 
    we abbreviate \(\mathcal{N}_ \delta := 
    	\mathcal{N}_ \delta 
        \left( \partial \Omega ^{h, k} \right)\)
    and decompose 
    \[
    	D = D \cap \mathcal{N}_ \delta \sqcup 
            D \setminus \mathcal{N}_ \delta,
    \]
    hence 
    \begin{align*} 
        \left\lvert D \right\rvert 
        &\leq \left\lvert 
            D \cap \mathcal{N}_ \delta  
        \right\rvert + \left\lvert 
            D \setminus \mathcal{N}_ \delta  
        \right\rvert \\
        & \leq \left\lvert \mathcal{N}_ \delta  \right\rvert +
        	\frac{1}{\delta } 
            \int _{D \setminus \mathcal{N}_ \delta }
            \dist \left( x, \partial \Omega ^{h,k} \right) dx \\
        & \leq C \delta + 
            \frac{1}{\delta } \cdot h\mathcal{D}_h \left( 
            	\Omega ^{h, k}, \Omega ^{h, k+1} 
            \right).
    \end{align*}
    The last inequality is by Lemma \ref{lem:tubular}, 
    assuming \(\delta \) is sufficiently small. 
    Note that we have a Lipschitz bound 
    on \(\partial \Omega ^{h, k}\) uniformly in \(h\) and \(k\). 
    We may therefore choose \(\delta = \sqrt{ 
        \frac{h \mathcal{D}_h \left( 
        	\Omega ^{h, k}, \Omega ^{h, k+1} 
        \right)}{C}}\) 
        once \(h\) is sufficiently small --- 
    we already procured a uniform upper bound on the dissipations. 
    We therefore have the upper bound 
    \begin{equation} 
    \label{eq:symm-diff-diss}
        \left\lvert D \right\rvert \leq C \sqrt{ 
            h \mathcal{D}_h \left( 
                \Omega ^{h, k} , \Omega ^{h, k+1} 
            \right)}. 
    \end{equation}
    Finally, 
    \eqref{eq:lhs-symm-diff} and \eqref{eq:symm-diff-diss} 
    together imply \eqref{eq:bary-diss}. 
\end{proof}

Now take any \(0 \leq t \leq s \leq \min(t+1, T)\). 
We write \(k = \left\lfloor \frac{t}{h} \right\rfloor \) 
and \(l = \left\lfloor \frac{s}{h} \right\rfloor \); 
the triangle inequality followed by Cauchy-Schwarz yields 
\begin{align*} 
    \left\lVert b^h(t) - b^h(s) \right\rVert 
    & \leq \sum _{j=k}^{l-1} 
        \left\lVert b ^{h,j} - b ^{h,j+1} \right\rVert \\ 
    & \leq \sqrt{l-k-2} \left( 
    	\sum _{j=k}^{l-1} 
        \left\lVert b ^{h,j} - b ^{h,j+1} \right\rVert^2
    \right) ^{\frac{1}{2}}.
\intertext{Now apply Lemma \ref{lem:bary-diss}.}
    \left\lVert b^h(t) - b^h(s) \right\rVert
    & \leq \sqrt{\frac{s-t}{h}} \left( 
    	\sum _{j=k}^{l-1} h \mathcal{D}_h \left( 
        	\Omega ^{h, j}, \Omega ^{h, j+1} 
        \right) 
    \right) ^{\frac{1}{2}}. 
\intertext{Using the dissipation inequality 
    \eqref{eq:diss-inequality}, 
we get a telescoping sum that's ultimately bounded 
simply by \(\mathcal{E}_h \left( \Omega ^{h, k} \right)\). 
Applying \eqref{eq:excess-decay}, 
using \(s-t < 1\), then relabelling constants, we conclude } 
    \left\lVert b^h(t) - b^h(s) \right\rVert
    & \leq C e ^{-t/C }. 
\end{align*}
Finally, 
to extend this to arbitrary times \(0 \leq t \leq s \leq T\), 
we can iterate this bound 
and sum the resulting geometric series: 
\begin{align*} 
    \left\lVert b^h(t) - b^h(s) \right\rVert 
    & \leq \sum _{k=0}^{\left\lfloor t-s \right\rfloor } 
    	\left\lVert b^h(t+k) - b ^{h}(t + k+1) \right\rVert \\ 
    & \leq \sum _{k=0}^{\left\lfloor t-s \right\rfloor } 
    	C \exp \left( -\frac{t+k}{C} \right) \\
    & \leq C \exp \left( -\frac{t}{C} \right).
\end{align*}
\qed


\bibliographystyle{abbrv}
\bibliography{main}

\end{document}